\documentclass[a4paper, 11pt]{amsart}
\usepackage[margin=1in]{geometry}
\usepackage[utf8]{inputenc}
\usepackage[T1]{fontenc}
\usepackage{amssymb, amsmath, amsfonts}
\usepackage{mathtools}
\usepackage{enumitem}
\usepackage{booktabs}
\usepackage{multirow}%
\usepackage{colortbl}%
\usepackage{pgfplots}
\pgfplotsset{compat=1.18}
\colorlet{regI}{red!75!black!80}\colorlet{regII}{regI}\colorlet{regIII}{regI}\colorlet{regIV}{blue!70!black}\colorlet{regV}{green!45!black}\colorlet{regVI}{regI}\colorlet{regFail}{gray}
\usetikzlibrary{patterns,calc,positioning,arrows.meta,decorations.pathreplacing}
\usepackage[protrusion=true,expansion=false]{microtype}
\usepackage[hidelinks]{hyperref}
\usepackage{aliascnt}
\hypersetup{
  pdftitle={Mean Densities and Wave Selection at the Conserved-Hopf Onset of the Nonreciprocal Cahn-Hilliard Model},
  pdfauthor={Taylan Şengül}
}

\newcommand{\abs}[1]{\lvert #1 \rvert}
\makeatletter
\newcommand{\headbreak}{\leavevmode\@beginparpenalty\@M}
\makeatother
\renewcommand{\Re}{\operatorname{Re}}
\renewcommand{\Im}{\operatorname{Im}}
\newcommand{\tr}{\operatorname{tr}}
\newtheorem{theorem}{Theorem}[section]
\newaliascnt{proposition}{theorem}
\newtheorem{proposition}[proposition]{Proposition}
\aliascntresetthe{proposition}
\newaliascnt{lemma}{theorem}
\newtheorem{lemma}[lemma]{Lemma}
\aliascntresetthe{lemma}
\newaliascnt{corollary}{theorem}
\newtheorem{corollary}[corollary]{Corollary}
\aliascntresetthe{corollary}
\theoremstyle{remark}
\newtheorem{remark}{Remark}[section]

\theoremstyle{plain}

\title[Mean Densities and Wave Selection in the NRCH Model]{Mean Densities and Wave Selection at the Conserved-Hopf Onset of the Nonreciprocal Cahn--Hilliard Model}

\author[Şengül]{Taylan Şengül}
\address{Department of Mathematics, Marmara University, 34722 Istanbul, Turkey}
\email{taylan.sengul@marmara.edu.tr}
\date{\today}

\begin{document}

\begin{abstract}
At a Hopf bifurcation with $O(2)$ symmetry there are generically three outcomes: a continuous transition to stable traveling waves, a continuous transition to stable standing waves, or a jump.
At the conserved-Hopf instability of the nonreciprocal Cahn--Hilliard model on a circle with zero mean densities, the transition is always continuous, to stable traveling waves.
When the means are nonzero, quadratic nonlinearities enter the normal form coefficients through the second harmonic and make the other two outcomes possible.
We show that in the long-wave limit one real parameter $\theta$, the strength of the quadratic terms relative to the cubic ones, decides between a jump and a continuous transition to stable traveling waves.
Near the zero-frequency line, $\omega=0$, the transition is a jump when the driving species is the stiff one and has the larger weighted mean.
Moreover, stable standing waves can appear in a window $\omega^2<C/\ell$ for large domain length $\ell$.
We extend the long-wave law to general two-field conserved-Hopf systems with constant mobilities.
Direct simulations agree with these predictions.
\end{abstract}

\maketitle

\section{Introduction}

Nonreciprocal interactions between two species can turn relaxational phase separation into persistent oscillations and traveling patterns~\cite{saha2020scalar,you2020nonreciprocity,fruchart2021nonreciprocal}.
A minimal model is the nonreciprocal Cahn--Hilliard (NRCH) system~\cite{greve2024amplitude} for two conserved order parameters,
\begin{equation}\label{eq:nrch}
\begin{aligned}
\partial_t\varphi_1&=\partial_x^2\bigl(-\sigma_1\varphi_1+\varphi_1^3-\partial_x^2\varphi_1-(\rho+\alpha)\varphi_2\bigr),\\
\partial_t\varphi_2&=\partial_x^2\bigl(-\sigma_2\varphi_2+\varphi_2^3-\kappa\,\partial_x^2\varphi_2-(\rho-\alpha)\varphi_1\bigr),
\end{aligned}
\end{equation}
on a periodic domain of length $\ell$, with $\sigma_1,\sigma_2$ the spinodal parameters, $\rho$ a reciprocal and $\alpha$ a nonreciprocal coupling, and $\kappa>0$ a stiffness ratio.
The mean densities $\bar\varphi_i=\frac1\ell\int_0^\ell\varphi_i\,dx$ are conserved.
When $\abs\alpha>\abs\rho$, the homogeneous state can lose its stability through the conserved-Hopf instability~\cite{frohoff2021suppression,frohoff2023universal}, an oscillatory instability of the longest waves.
The longest wave on the periodic domain has wavenumber $\varepsilon=2\pi/\ell$, and we write $\varepsilon^2(\lambda\pm i\omega)$ for the eigenvalues of the linearization at this wavenumber.
We call $\omega$ the scaled frequency.
On the periodic domain the system is $O(2)$-equivariant, under translations and the reflection $(x,\varphi_i)\mapsto(-x,\varphi_i)$, so the onset is an $O(2)$-Hopf bifurcation~\cite{vangils1986hopf,golubitsky2012singularities,crawford1991symmetry}, whose two branches are traveling and standing waves.
The real parts of the two coefficients of its cubic normal form decide whether the transition is continuous, to a stable small-amplitude wave, or a jump, and which branch is stable.

For zero mean densities the amplitude equation of~\eqref{eq:nrch} in a large domain predicts stable traveling waves and unstable standing waves~\cite{greve2024amplitude}.
At nonzero means the amplitude equation is only outlined~\cite{greve2024amplitude}.
For a single Cahn--Hilliard field an arbitrarily small nonzero mean turns the transition into a jump in the long-wave limit~\cite{novickcohen1985nonlinear}.
Our first motivation is the effect of the means $\bar\varphi_i$ on the transition and wave selection.

Our second motivation is the behavior near the zero-frequency line $\omega=0$.
Brauns and Marchetti~\cite{brauns2024nonreciprocal} simulated the case $\rho=\kappa=0$ of~\eqref{eq:nrch} with a linear second equation, which we call the Brauns--Marchetti model.
In simulations they found a subcritical onset near that line, a supercritical one away from it, and no stable standing waves~\cite{brauns2024nonreciprocal}.
They suggest that an amplitude equation might explain the absence of stable standing waves~\cite{brauns2024nonreciprocal}.

We treat the primary Hopf onset of~\eqref{eq:nrch} for arbitrary mean densities.
\begin{enumerate}[label=(\roman*)]
\item
At a fixed domain size the normal form coefficients realize all six sign patterns of the generic $O(2)$-Hopf bifurcation, with three outcomes at onset: a jump, stable traveling waves or stable standing waves (\autoref{tab:regions}, \autoref{fig:vertex}).
The cubic nonlinearities alone give stable traveling waves (\autoref{prop:contributions}).
The other two outcomes arise when the quadratic terms induced by nonzero means act through the second harmonic.
\item
In the long-wave limit $\ell\to\infty$ at fixed scaled frequency $\omega$ the transition is determined by the quadratic strength $\theta$ (\autoref{thm:longwave}),
\[
\theta=\nu\,\frac{\cos\psi}{\sin^2\psi},\qquad
\nu=\frac{(\rho+\alpha)\bar\varphi_1^2-(\alpha-\rho)\bar\varphi_2^2}{\alpha\sqrt{\alpha^2-\rho^2}},
\]
where $\psi$ is the phase lag in time between the two densities on the bifurcating waves, and $\nu$ is the imbalance of the weighted means.
The transition is a jump when $1+6\theta<0$, that is, when the quadratic terms ($6\theta$) destabilize more than the cubic terms ($1$) stabilize (\autoref{rem:longwave}(a)).
It is continuous with stable traveling waves when $1+6\theta>0$.
\item
Near the zero-frequency line, in the long-wave limit, the first instability is oscillatory only when the driver (\autoref{sec:setup}) is at least as stiff as the other species (\autoref{thm:window}(b)).
Then, when the imbalance $\nu$ is nonzero at $\omega=0$, the transition is a jump for $\theta<0$, and for $\theta>0$ stable standing waves can be selected in a window $\omega^2=O(\ell^{-1})$ (\autoref{thm:window}).
\end{enumerate}

In (ii) and (iii) a jump requires the driver to have the larger weighted mean in absolute value ($\theta<0$), together with $\sigma_1\ne\sigma_2$ or $\rho\ne0$ (\autoref{cor:jump}).

\emph{Universality of the long-wave law.}
The NRCH model is a special case of the generic amplitude equation of reaction--diffusion systems with two conservation laws~\cite{frohoff2023universal}, which has general quadratic and cubic terms.
In~\cite{frohoff2023universal} this equation is derived, and the type of the transition and the selection between traveling and standing waves are left open.
We extend the long-wave law (ii) to it for constant mobilities, with a parameter $\Theta$ that reduces to $\theta$ in the NRCH model (\autoref{thm:general}).
The outcomes are as follows.
\begin{center}
\renewcommand{\arraystretch}{1.3}\setlength{\tabcolsep}{3.5pt}
\begin{tabular}{lccc}
\toprule
 & $\Theta<-\tfrac14$ & $-\tfrac14<\Theta<-\tfrac16$ & $\Theta>-\tfrac16$\\
\midrule
cubic terms stabilize, as in~\eqref{eq:nrch} & jump & jump & stable traveling waves
\\
cubic terms destabilize & stable standing waves & jump & jump
\\
\bottomrule
\end{tabular}
\end{center}

\emph{Method.}
\"Ozer, \c{S}eng\"ul and Tiryakioglu~\cite{ozersengultiryakioglu2026} give the center manifold reduction and closed forms for the normal form coefficients for a class of mass-conserving two-component systems.
For $\kappa>0$, a change of variables puts~\eqref{eq:nrch} in their framework, so their center manifold theorem~\cite{ozersengultiryakioglu2026} gives the reduction (\autoref{thm:reduction}).
Direct simulations, independent of the reduction, check the results (\autoref{sec:numerics}).

\emph{Brauns--Marchetti model.}
This model has $\kappa=0$, and we prove the reduction only for $\kappa>0$ (\autoref{thm:reduction}).
Even so, the formal predictions of the long-wave law (\autoref{prop:bm}(a)) hold in our simulations of it at the points we tested (\autoref{sec:num-bm}).
Near the zero-frequency line they give a jump with no stable small-amplitude standing wave, in line with the subcritical onset found in~\cite{brauns2024nonreciprocal}.

\emph{Related work.}
Two recent works give the normal form at a nonreciprocal oscillatory onset.
Tateyama et al.\ give the $O(2)$-Hopf normal form of a nonreciprocal Swift--Hohenberg model~\cite{tateyama2026higher}.
They relate their model to the NRCH model through a one-mode approximation~\cite{tateyama2026higher}, which misses the quadratic contributions of nonzero means (\autoref{prop:contributions}).
Fang, Tohidi and Zhang reduce a zero-mean NRCH model on a closed surface to a center manifold at the conserved-Hopf onset~\cite{fang2026geometry}.
On a flat torus they find stable traveling waves and unstable standing waves.
For the NRCH model, stable standing waves are known from a secondary bifurcation, a Hopf bifurcation of a stationary state at zero means~\cite[Figs.~11(c) and~12(c)]{frohoff2021suppression}.
For a nonlocal nonreciprocal two-species aggregation--diffusion system on a periodic interval, Gess and Nikolaev compute the Hopf coefficient of the standing wave branch, restricted to even functions, and find that the second harmonic decides its direction~\cite{gess2026longtime}.
For a nonreciprocal McKean--Vlasov equation, Arjun et al.\ find in simulations a jump to standing waves and a continuous onset of traveling waves, and interpret them by the normal form~\eqref{eq:nf} without computing its coefficients~\cite{arjun2026nonreciprocal}.

\section{Setting and linear stability}\label{sec:setup}

This section sets up the notation and gives the Hopf condition (\autoref{lem:pes}).
The Hopf bifurcation is possible only when $\abs\alpha>\abs\rho$ (\autoref{rem:setup}).
Physically, this means that one species is attracted to the other while the other is repelled by it.
We take $\alpha>\abs\rho$, so that species~1 is attracted ($\rho+\alpha>0$) and species~2 is repelled ($\rho-\alpha<0$).
This is no loss of generality, since $\varphi_2\mapsto-\varphi_2$ changes $(\rho,\alpha,\bar\varphi_2)$ to $(-\rho,-\alpha,-\bar\varphi_2)$.
We set
\begin{equation}\label{eq:ai}
a_i:=\sigma_i-3\bar\varphi_i^2 ,
\end{equation}
and
\begin{equation}\label{eq:Pr}
P:=\rho+\alpha,\qquad r:=\sqrt{\alpha^2-\rho^2},
\end{equation}
so that $r^2=P(\alpha-\rho)$.
The zero-mean deviations $u_i=\varphi_i-\bar\varphi_i$ satisfy
\begin{equation}\label{eq:dev}
\begin{aligned}
\partial_tu_1&=\partial_x^2\bigl(-a_1u_1-\partial_x^2u_1-P\,u_2+3\bar\varphi_1u_1^2+u_1^3\bigr),\\
\partial_tu_2&=\partial_x^2\bigl(-a_2u_2-\kappa\,\partial_x^2u_2-(\rho-\alpha)\,u_1+3\bar\varphi_2u_2^2+u_2^3\bigr).
\end{aligned}
\end{equation}
We call the zero solution of~\eqref{eq:dev}, that is, $\varphi_i=\bar\varphi_i$, the homogeneous state.

\begin{figure}[t]
\centering
\includegraphics{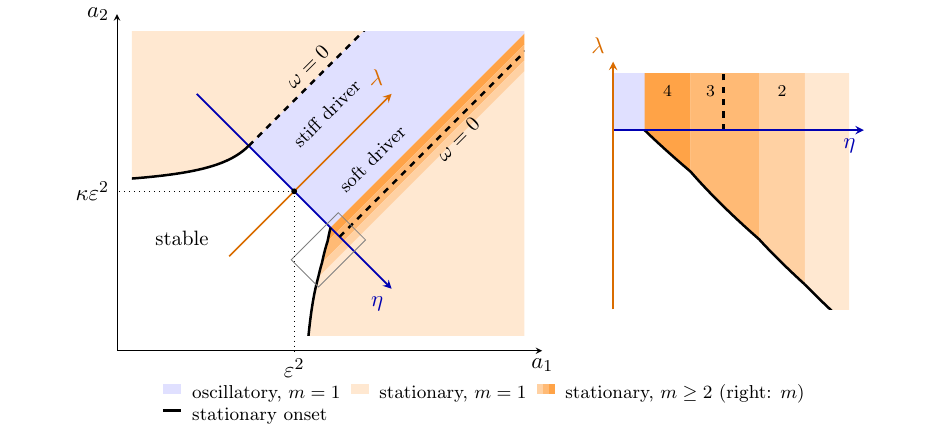}%
\caption{
Onset coordinates~\eqref{eq:a-eta} at fixed $\varepsilon$, with $\kappa=4$ and $r=50\varepsilon^2$.
The dashed lines are the zero-frequency line $\omega=0$, $\eta=\pm r$.
The driver sides are drawn for $\kappa>1$.
The thick curves mark stationary onset.
On the $m=1$ portions they satisfy $\lambda^2+\omega^2=0$.
Right: the marked corner in $(\eta,\lambda)$.}
\label{fig:onset}
\end{figure}

\begin{figure}[t]
\centering
\includegraphics{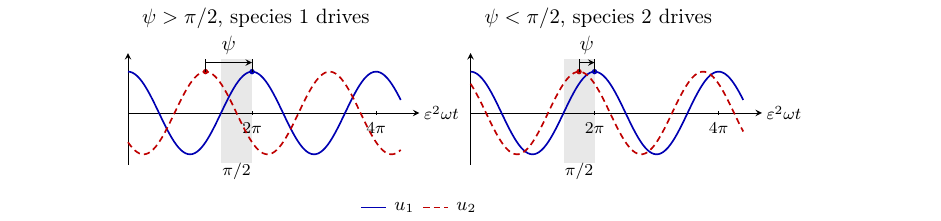}%
\caption{
The phase lag $\psi$ of~\eqref{eq:psi}: the two fields at a fixed point on a bifurcating wave, at leading order (schematic, drawn with equal amplitudes).
}
\label{fig:lag}
\end{figure}

We write $\varepsilon=2\pi/\ell$ for the first wavenumber.
Instead of $(a_1,a_2)$ we use the \textbf{onset coordinates} $(\eta,\lambda)$ at fixed $\varepsilon$ (\autoref{fig:onset}), defined by
\begin{equation}\label{eq:a-eta}
a_1=\varepsilon^2+\eta+\lambda,\qquad a_2=\kappa\varepsilon^2-\eta+\lambda,
\end{equation}
and we set
\begin{equation}\label{eq:J}
J:=\begin{pmatrix}\eta & P\\ \rho-\alpha & -\eta\end{pmatrix}.
\end{equation}
The linear part of~\eqref{eq:dev} on the Fourier mode $e^{im\varepsilon x}$ has the symbol
\begin{equation}\label{eq:Sm}
S_m=m^2\varepsilon^2\bigl(\lambda I+J-(m^2-1)\varepsilon^2\operatorname{diag}(1,\kappa)\bigr).
\end{equation}
The control parameter is $\lambda$.
The eigenvalues of $S_1=\varepsilon^2(\lambda I+J)$ are $\varepsilon^2(\lambda\pm i\omega)$, where
\begin{equation}\label{eq:omega}
\omega^2:=\det J=r^2-\eta^2.
\end{equation}
We have $\omega^2<0$ when $\abs\eta>r$, and the eigenvalues of $S_1$ are then real.
For $m\ge1$ we set
\begin{equation}\label{eq:fm}
f_m:=\frac{\det S_m|_{\lambda=0}}{m^4\varepsilon^4}=\omega^2+\eta(1-\kappa)(m^2-1)\varepsilon^2+\kappa(m^2-1)^2\varepsilon^4,
\end{equation}
so that $f_1=\omega^2$.
When $\omega^2>0$, we take $\omega>0$, and the blocks $S_{\pm1}$ have the eigenvectors $q$ and $\bar q$,
\begin{equation}\label{eq:q}
q:=(P,\,i\omega-\eta)=(P,\,re^{i\psi}),
\end{equation}
where the phase lag $\psi\in(0,\pi)$ is defined by
\begin{equation}\label{eq:psi}
\eta=-r\cos\psi,\qquad \omega=r\sin\psi.
\end{equation}
On the bifurcating waves $u_1$ lags $u_2$ by $\psi$ in time, at leading order (\autoref{fig:lag}, \autoref{thm:reduction}).

\emph{Driver and stiffness.}
At the onset ($\lambda=0$), the first modes of species~1 and~2 would grow at the rates $\varepsilon^2\eta$ and $-\varepsilon^2\eta$ without interspecies interaction ($\rho=\alpha=0$).
We call the species with the positive growth rate the \textbf{driver}.
It is species~1 if $\eta>0$ and species~2 if $\eta<0$.
By~\eqref{eq:psi} the driver is species~2 when $\psi<\pi/2$ and species~1 when $\psi>\pi/2$ (\autoref{fig:lag}).
Species~2 is stiffer (larger $\partial_x^4$ coefficient) than species~1 if $\kappa>1$ and softer if $\kappa<1$.
The driver is \textbf{stiff} if $\eta(1-\kappa)\ge0$, that is, at least as stiff as the other species, and \textbf{soft} if $\eta(1-\kappa)<0$.
We count the cases $\eta=0$ (no driver) and $\kappa=1$ (equal stiffnesses) as stiff.

\emph{Zero-frequency line.}
The \textbf{zero-frequency line} $\omega=0$ is the pair of lines $\eta=\pm r$ of \autoref{fig:onset}.
On this line the phase lag~\eqref{eq:psi} is undefined, and it tends to $0$ at $\eta=-r$ (in phase) and to $\pi$ at $\eta=r$ (antiphase).
It is called the drift-pitchfork line in~\cite{brauns2024nonreciprocal} and the line of exceptional points in~\cite{saha2020scalar}.

\begin{lemma}[Hopf onset]\label{lem:pes}
\begin{enumerate}[label=(\alph*)]
\item\hypertarget{lemma.2.1}{}The homogeneous state is linearly stable for every $\lambda<0$ and undergoes a Hopf instability at $\lambda=0$, with no other critical mode, if and only if
\begin{equation}\label{eq:H}
f_m>0\quad\text{for all } m\ge1 .
\end{equation}
The critical eigenvalues are $\varepsilon^2(\lambda\pm i\omega)$, with multiplicity two, from the first modes $m=\pm1$.
For small $\abs\lambda$ the rest of the spectrum has real part below a negative constant independent of $\lambda$.

\item For a stiff driver, \eqref{eq:H} holds if and only if $\omega^2>0$.
For a soft driver, \eqref{eq:H} holds for every $\varepsilon>0$ if and only if $\omega^2>\omega_c^2$, where
\begin{equation}\label{eq:omegac}
\omega_c^2:=\frac{\eta^2(1-\kappa)^2}{4\kappa}.
\end{equation}
\end{enumerate}
\end{lemma}
We prove the lemma in \autoref{sec:pf-pes}.

\begin{remark}\label{rem:setup}
Since $f_1=\omega^2=\alpha^2-\rho^2-\eta^2$ by~\eqref{eq:omega} and~\eqref{eq:Pr}, \eqref{eq:H} requires $\abs\alpha>\abs\rho$.
When~\eqref{eq:H} fails, the primary instability is stationary (Turing) or degenerate~\cite{frohoff2021suppression}.
\end{remark}

\section{Main results}\label{sec:results}

\autoref{thm:reduction} is the reduction of~\eqref{eq:nrch} to the normal form of the $O(2)$-Hopf bifurcation, valid for $\abs\lambda\ll1$.
Its part~(b) is the classical classification of that bifurcation~\cite{vangils1986hopf,crawford1991symmetry}, stated for~\eqref{eq:nrch}.
\autoref{prop:zeromeans} says that at zero mean densities~\eqref{eq:nrch} always selects stable traveling waves.
\autoref{thm:longwave} is the long-wave law, which gives the selection for $\varepsilon\ll1$ at a fixed frequency $\omega$.
\autoref{thm:window} gives it near the zero-frequency line, for $\varepsilon\ll\omega\ll1$.
\autoref{cor:jump} states what a jump requires in these two regimes.
\autoref{thm:general} generalizes \autoref{thm:longwave} to two conserved fields with constant mobilities and arbitrary quadratic and cubic terms.

Since~\eqref{eq:nrch} conserves both densities, attraction and stability below are with respect to perturbations that keep the mean densities.

\begin{theorem}[Reduction]\label{thm:reduction}
Assume~\eqref{eq:H}.
Then there is $\lambda_0>0$ such that the following hold for $\abs\lambda<\lambda_0$.
\begin{enumerate}[label=(\alph*)]
\item
The homogeneous state of~\eqref{eq:nrch} has a four-dimensional $O(2)$-equivariant center manifold, locally exponentially attracting in $H^4\times H^3$.
It has coordinates $(A,B)\in\mathbb C^2$ in which
\begin{equation}\label{eq:expansion}
(\varphi_1-\bar\varphi_1,\ \varphi_2-\bar\varphi_2)=Aqe^{i\varepsilon x}+B\bar qe^{i\varepsilon x}+\text{c.c.}+O(\abs A^2+\abs B^2),
\end{equation}
with $q$ as in~\eqref{eq:q}, and the flow is
\begin{equation}\label{eq:nf}
\begin{aligned}
\dot A&=\varepsilon^2(\lambda+i\omega)A+A\bigl(\zeta\abs A^2+\xi\abs B^2\bigr),\\
\dot B&=\varepsilon^2(\lambda-i\omega)B+B\bigl(\bar\xi\abs A^2+\bar\zeta\abs B^2\bigr)
\end{aligned}
\end{equation}
up to $O\bigl(\abs\lambda\abs{(A,B)}^3+\abs{(A,B)}^5\bigr)$.
\item
For $\lambda\Re\zeta<0$ the system~\eqref{eq:nrch} has a traveling wave, and for $\lambda\Re(\zeta+\xi)<0$ a standing wave.
Each is unique up to shifts of $x$ and $t$ and the reflection $x\mapsto-x$.
In the regions of \autoref{tab:regions}, each wave is orbitally asymptotically stable in $H^4\times H^3$ if the table marks it stable, and unstable otherwise.
\end{enumerate}
\end{theorem}

The coefficients $\zeta,\xi$ are explicit (\autoref{prop:coefficients}).

\begin{remark}\label{rem:space}
The space $H^4\times H^3$ treats the two fields differently, although both fields of~\eqref{eq:nrch} are of fourth order.
The proof (\autoref{sec:pf-cov}) works with the primitive of $\varphi_2$, as the setting of~\cite{ozersengultiryakioglu2026} requires, and this costs one derivative in the second field.
Attraction and stability in $H^4\times H^4$ follow by parabolic smoothing, which we do not pursue.
\end{remark}

To leading order in $\lambda$, the waves of~(b) are the solutions of~\eqref{eq:nf}
\begin{equation}\label{eq:waves}
\begin{alignedat}{4}
&\text{traveling:}&\quad (A,B)&=\abs A\,(e^{i\Omega t},\,0),&\quad \abs A^2&=-\frac{\varepsilon^2\lambda}{\Re\zeta},&\quad \Omega&=\varepsilon^2\omega+\Im\zeta\,\abs A^2,\\
&\text{standing:}&\quad (A,B)&=\abs A\,(e^{i\Omega t},\,e^{-i\Omega t}),&\quad \abs A^2&=-\frac{\varepsilon^2\lambda}{\Re(\zeta+\xi)},&\quad \Omega&=\varepsilon^2\omega+\Im(\zeta+\xi)\,\abs A^2.
\end{alignedat}
\end{equation}
By~\eqref{eq:expansion}, up to a relative error $O(\abs\lambda)$ the first modes $m=\pm1$ of $\varphi_1$ have amplitude $2P\abs A$ on the traveling wave and $4P\abs A$ on the standing wave.

Following~\cite{ma2019phase}, the transition is \textbf{continuous} when a traveling or standing wave of~(b) is stable for $0<\lambda<\lambda_0$.
Its amplitude then tends to zero with $\lambda$ by~\eqref{eq:waves}.
The transition is a \textbf{jump} when no traveling or standing wave of~(b) is stable for $0<\lambda<\lambda_0$.
The constant $\lambda_0$ is at most $\tfrac32(1+\kappa)\varepsilon^2$, since $\tr S_2=4\varepsilon^2\bigl(2\lambda-3(1+\kappa)\varepsilon^2\bigr)$ is positive beyond that value, so the second mode is unstable.

\begin{table}[ht]
\centering
\begin{tabular}{cccclll}
\toprule
region & $\Re\zeta$ & $\Re(\zeta+\xi)$ & $\Re(\zeta-\xi)$ & TW & SW & transition\\
\midrule
I   & $+$ & $+$ & $+$ & saddle, sub   & unstable, sub & jump
\\
II  & $+$ & $+$ & $-$ & unstable, sub & saddle, sub   & jump
\\
III & $-$ & $+$ & $-$ & saddle, sup   & saddle, sub   & jump
\\
IV  & $-$ & $-$ & $-$ & saddle, sup   & stable, sup   & continuous
\\
V   & $-$ & $-$ & $+$ & stable, sup   & saddle, sup   & continuous
\\
VI  & $+$ & $-$ & $+$ & saddle, sub   & saddle, sup   & jump
\\
\bottomrule
\end{tabular}
\caption{%
Generic transition regions~\cite{vangils1986hopf,crawford1991symmetry}, labeled as in~\cite{ozersengultiryakioglu2026}.
Signs of the real parts of the coefficients of~\eqref{eq:nf} and orbital stability of the bifurcating traveling (TW) and standing (SW) waves.
Sup marks a branch for $\lambda>0$ (supercritical) and sub a branch for $\lambda<0$ (subcritical).}
\label{tab:regions}
\end{table}

\begin{proposition}[Zero means]\label{prop:zeromeans}
Let $\bar\varphi_1=\bar\varphi_2=0$ and assume~\eqref{eq:H}.
Then $\Re\zeta=-3\alpha P\varepsilon^2$ and $\xi=2\zeta$, and the parameters lie in Region~V (continuous, stable traveling waves).
\end{proposition}

\begin{proof}
At zero means the quadratic terms of~\eqref{eq:dev} vanish, so $\zeta$ and $\xi$ are the cubic contributions of \autoref{prop:contributions}.
Hence $\Re(\zeta+\xi)=3\Re\zeta<0$ and $\Re(\zeta-\xi)=-\Re\zeta>0$.
\end{proof}

\begin{figure}[t]
\centering
\includegraphics{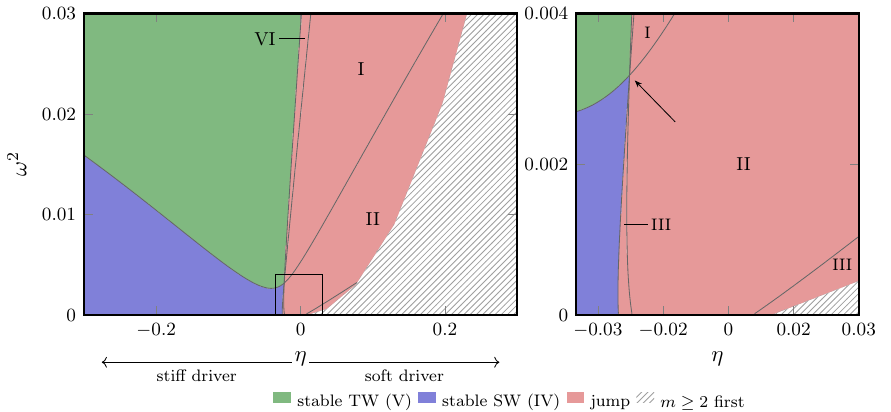}%
\caption{\autoref{thm:reduction}(b) at $\varepsilon=0.05$: regions in the $(\eta,\omega^2)$ plane, from the exact coefficients of \autoref{prop:coefficients} at $P=1$, $\kappa=4$, $(\bar\varphi_1,\bar\varphi_2)=(0.3,0)$.
The boundaries are the zero sets of $\Re\zeta$, $\Re(\zeta+\xi)$ and $\Re(\zeta-\xi)$, which meet where $\Re\zeta=\Re\xi=0$ (arrow).
}
\label{fig:vertex}
\end{figure}

At a fixed domain size and nonzero means, all six regions occur (\autoref{fig:vertex}).

Scaling each mean by the coupling in its own equation gives the \textbf{weighted means} $n_1$, $n_2$ and their \textbf{imbalance} $\nu$,
\begin{equation}\label{eq:n}
n_1:=\bar\varphi_1\sqrt{\frac{P}{r\alpha}},\qquad
n_2:=\bar\varphi_2\sqrt{\frac{\alpha-\rho}{r\alpha}},\qquad
\nu:=n_1^2-n_2^2,
\end{equation}
and define the \textbf{quadratic strength}
\begin{equation}\label{eq:theta}
\theta:=\frac{\nu\cos\psi}{\sin^2\psi}=-\frac{r\eta\nu}{\omega^2},
\end{equation}
where the second form follows from~\eqref{eq:psi}.

\begin{theorem}[Long-wave law]\label{thm:longwave}
Fix $\eta$, $P>0$, $\kappa$, $\bar\varphi_1$, $\bar\varphi_2$, regard $\alpha$ and $\rho$ as functions of $\omega$ by~\eqref{eq:Pr} and~\eqref{eq:omega}, and let $0<\omega_1<\omega_2$, with $\omega_1>\omega_c$ for a soft driver (\autoref{lem:pes}(b)).
There are $\varepsilon_1>0$, $C>0$ and functions $\theta_1(\varepsilon)$, $\theta_2(\varepsilon)$ of $\omega$ with $\abs{\theta_1+1/6}\le C\varepsilon^2$ and $\abs{\theta_2+1/4}\le C\varepsilon^2$ on $[\omega_1,\omega_2]$, such that for $0<\varepsilon<\varepsilon_1$ every $\omega\in[\omega_1,\omega_2]$ lies in
\begin{enumerate}[label=(\alph*)]
\item
Region~V (continuous, stable traveling waves) if $\theta>\theta_1(\varepsilon)$,
\item
Region~VI (jump) if $\theta_2(\varepsilon)<\theta<\theta_1(\varepsilon)$,
\item
Region~I (jump) if $\theta<\theta_2(\varepsilon)$.
\end{enumerate}
\end{theorem}

\begin{figure}[b]
\centering
\includegraphics{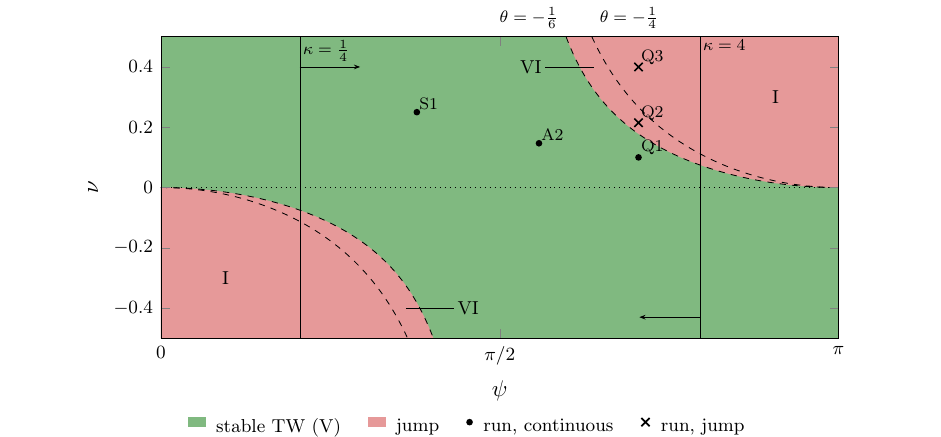}%
\caption{%
\autoref{thm:longwave}: the regions of the long-wave law in the plane of the phase lag $\psi$ and the weighted mean imbalance $\nu$, for $\varepsilon\to0$ at each point.
The thin vertical lines mark the limit $\omega^2=\omega_c^2$ of the Hopf condition for a soft driver (\autoref{lem:pes}(b)), at $\kappa=4$ and $\kappa=\tfrac14$.
The arrows point to the side where $\omega^2>\omega_c^2$.
The marked points are direct simulations (\autoref{sec:numerics}), S1 and A2 at $\varepsilon=0.2$ and Q1--Q3 at $\varepsilon=0.1$.}
\label{fig:longwave}
\end{figure}

\begin{remark}[On \autoref{thm:longwave}]\label{rem:longwave}\headbreak
\begin{enumerate}[label=(\alph*)]
\item
\emph{Thresholds.} The thresholds come from the expansion of the coefficients of~\eqref{eq:nf} as $\varepsilon\to0$, which follows from~\eqref{eq:cubic} and~\eqref{eq:quadratic},
\begin{equation}\label{eq:lw}
\begin{gathered}
\Re\zeta=-3\alpha P\varepsilon^2(1+6\theta)+O(\varepsilon^4),\qquad
\Re(\zeta+\xi)=-9\alpha P\varepsilon^2(1+4\theta)+O(\varepsilon^4),\\
\Re(\zeta-\xi)=3\alpha P\varepsilon^2+O(\varepsilon^4).
\end{gathered}
\end{equation}
In $1+6\theta$ and $1+4\theta$ the $1$ comes from the cubic nonlinearity and the multiple of $\theta$ from the quadratic one.
The transition is continuous exactly when $\Re\zeta$ and $\Re(\zeta+\xi)$ are both negative.
We say that a nonlinearity \textbf{stabilizes} when its contribution to these two real parts is negative, and that it \textbf{destabilizes} when the contribution is positive.
Since $\alpha P>0$, the cubic terms of~\eqref{eq:nrch} stabilize, and the quadratic terms stabilize for $\theta>0$ and destabilize for $\theta<0$.
\item
\emph{Exchange of the species.} The map $(\varphi_1,\varphi_2)(x,t)\mapsto(\varphi_2,-\varphi_1)(\sqrt\kappa\,x,\kappa t)$ takes~\eqref{eq:nrch} to itself with $(\sigma_1,\sigma_2,\rho,\kappa,\ell)$ replaced by $(\sigma_2,\sigma_1,-\rho,1/\kappa,\ell/\sqrt\kappa)$.
It acts as $(\psi,\nu)\mapsto(\pi-\psi,-\nu)$ and leaves $\theta$ unchanged.
So \autoref{fig:longwave} is symmetric about the point $(\pi/2,0)$.
The map preserves the classes of stiff and soft drivers.
\end{enumerate}
\end{remark}

We set
\begin{equation}\label{eq:S}
\begin{gathered}
W:=\frac{\omega^2}{\varepsilon},\qquad s:=-\operatorname{sgn}\eta,\\
S:=(n_1-sn_2)\bigl((\kappa+7)n_1-s(7\kappa+1)n_2\bigr),\\
W_*^2:=2\abs\eta^3S.
\end{gathered}
\end{equation}
The number $W_*^2$ is negative when $S<0$, and for $S>0$ we let $W_*$ be its positive root.
In $S$ and $W_*$, $n_1$ and $n_2$ take their values at $\omega=0$ with $\eta$ and $P$ fixed, and $\nu_0$ is the value of $\nu$ there,
\begin{equation}\label{eq:n0}
n_1=\bar\varphi_1P\sqrt{\frac{2}{\abs\eta(P^2+\eta^2)}},\qquad
n_2=\bar\varphi_2\sqrt{\frac{2\abs\eta}{P^2+\eta^2}},\qquad
\nu_0=\frac{2(P^2\bar\varphi_1^2-\eta^2\bar\varphi_2^2)}{\abs\eta(P^2+\eta^2)}.
\end{equation}
By \autoref{lem:layer}, as $\varepsilon\to0$ at fixed $W>0$,
\[
\Re(\zeta-\xi)=3\alpha P\Bigl(1-\frac{W_*^2}{W^2}\Bigr)\varepsilon^2+O(\varepsilon^3).
\]
For $S>0$ the sign reverses at $W=W_*$, that is, at $\omega^2=W_*\varepsilon$.
So the $O(\varepsilon^4)$ in the last line of~\eqref{eq:lw} contains a term of order $\varepsilon^4/\omega^4$, which is as large as the leading term when $\omega^2$ is of order $\varepsilon$.
The next theorem covers $\varepsilon<c_0\,\omega$ with a constant $c_0>0$.

\begin{theorem}[Long-wave law near the zero-frequency line]\label{thm:window}
For any $\eta\ne0$, $P>0$ and $\bar\varphi_1,\bar\varphi_2,\kappa$, there are $c_0,\omega_0>0$ such that the following hold whenever $0<\omega<\omega_0$ and $0<\varepsilon<c_0\,\omega$.
\begin{enumerate}[label=(\alph*)]
\item
Assume that $\eta(1-\kappa)\ge0$ (stiff driver) and $\nu_0\ne0$.
If $S>0$, there is a function $W_1(\varepsilon)=W_*+O(\varepsilon)$ such that the parameters lie in
\begin{enumerate}[label=(\roman*),nosep]
\item
Region~IV (continuous, stable standing waves) if $\theta>0$ and $W<W_1(\varepsilon)$,
\item
Region~V (continuous, stable traveling waves) if $\theta>0$ and $W>W_1(\varepsilon)$,
\item
Region~II (jump) if $\theta<0$ and $W<W_1(\varepsilon)$,
\item
Region~I (jump) if $\theta<0$ and $W>W_1(\varepsilon)$.
\end{enumerate}
If $S<0$, then $\theta>0$ and the parameters lie in Region~V (continuous, stable traveling waves).
\item
When $\eta(1-\kappa)<0$ (soft driver), \eqref{eq:H} fails and the first instability is stationary, at a mode $m\ge2$.
\end{enumerate}
\end{theorem}

\begin{figure}[t]
\centering
\includegraphics{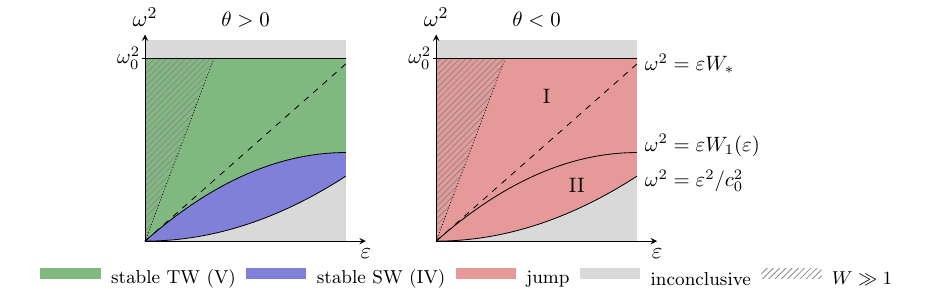}%
\caption{\autoref{thm:window}(a): schematic in the $(\varepsilon,\omega^2)$ plane, stiff driver, $S>0$, drawn with $W_1(\varepsilon)<W_*$.
The standing wave window is Region~IV in the left panel.
In the hatched sector, where $W\gg1$, \autoref{thm:longwave} applies too and gives the same regions.
For $\omega^2>\omega_0^2$ only \autoref{thm:longwave} applies.}
\label{fig:edge}
\end{figure}

We call the parameter band of \autoref{thm:window}(a)(i) the \textbf{standing wave window} (\autoref{fig:edge}).
At a fixed domain length $\ell$ it is the band $(2\pi/c_0\ell)^2<\omega^2<2\pi W_1/\ell$ of frequencies, which shrinks to zero as the domain grows.

\begin{figure}[t]
\centering
\includegraphics{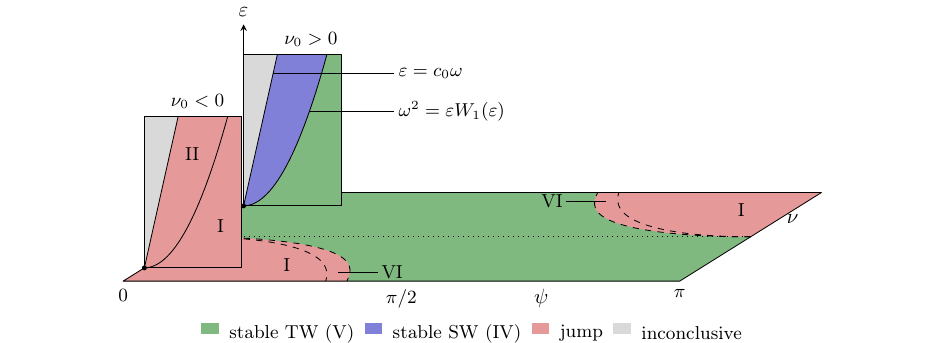}%
\caption{\autoref{thm:longwave} and \autoref{thm:window}(a) in one picture (schematic, $\kappa\ge1$, $S>0$).
The floor shows the regions of \autoref{fig:longwave}, the limit $\varepsilon\to0$.
The upright slices stand on the edge $\psi=0$ of the floor, where the driver is stiff, at $\nu_0>0$ and $\nu_0<0$.
They are the two panels of \autoref{fig:edge} in the variables $(\psi,\varepsilon)$, with $\omega=r\sin\psi$.
The standing wave window has width $\psi=O(\sqrt\varepsilon)$ and no area on the floor.}
\label{fig:slice}
\end{figure}

\begin{remark}[On \autoref{thm:window}]\label{rem:window}\headbreak
\begin{enumerate}[label=(\alph*)]
\item
\emph{Signs of the means.}
\autoref{thm:window} depends on the signs of the two means through $S$, while \autoref{thm:longwave} does not depend on their signs.
For instance, with $\eta<0$ and $\kappa=4$, at $(n_1,n_2)=(2,1)$ we have $S<0$ and stable traveling waves are selected, while at $(2,-1)$ we have $S>0$ and stable standing waves are selected for $W<W_1(\varepsilon)$.
\item
\emph{Comparison with \autoref{thm:longwave}.}
The two theorems overlap for a stiff driver with $\nu_0\ne0$, $S\ne0$, $\omega<\omega_0$ and $\varepsilon$ small enough depending on $\omega$ (\autoref{fig:slice}).
There $\theta\approx s\nu_0 r^2/\omega^2$ is large in absolute value, and both give Region~V for $s\nu_0>0$ and Region~I for $s\nu_0<0$.
\item \emph{Uniformity.}
The constants $c_0$ and $\omega_0$ can be taken locally uniform in $(\eta,P,\bar\varphi_1,\bar\varphi_2,\kappa)$ on the set where $\eta(1-\kappa)\ge0$, $\nu_0\ne0$ and $S\ne0$ (\autoref{sec:pf-layer}).
\autoref{thm:window} fixes $\eta$, so that $r^2=\eta^2+\omega^2$ varies with $\omega$.
At fixed $r$ and $P$, $\eta=\pm\sqrt{r^2-\omega^2}$ is analytic in $\omega^2$ near $0$.
So the expansion of \autoref{lem:layer} still holds, with $\eta=\pm r$ in $S$ and $W_*$, and part~(a) also holds at fixed $r$, in particular at fixed $\alpha$ and $\rho$.
\end{enumerate}
\end{remark}

\begin{corollary}[Jump condition]\label{cor:jump}
In the long-wave limit at fixed $\omega$ (\autoref{thm:longwave}) or at small $\omega$ with $\varepsilon\ll\omega$ (\autoref{thm:window}(a)), a jump requires both
\begin{enumerate}[label=(\roman*)]
\item the driver to have the larger $\abs{n_i}$ of~\eqref{eq:n}, that is, $\eta\nu>0$, and
\item unequal spinodal parameters $\sigma_i$ or a reciprocal coupling $\rho\ne0$.
\end{enumerate}
Together with~(i), each alternative in~(ii) admits a jump on its own.
\end{corollary}

We prove it in \autoref{sec:pf-jump}.

\emph{General conserved-Hopf systems.}
We consider two conserved fields with constant mobilities, whose deviations $U=(U_1,U_2)$ from their means obey
\begin{equation}\label{eq:gen-MK}
\partial_tU=-\partial_x^2\bigl(MU+K\partial_x^2U-N(U)\bigr),\qquad N(U)=b(U,U)+c(U,U,U),
\end{equation}
where $M$ and $K$ are real $2\times2$ matrices, $b$ is a symmetric bilinear and $c$ a symmetric trilinear map of $\mathbb R^2$ to itself, and the mobility matrix is absorbed into $M$, $K$ and $N$.
This is the generic amplitude equation of the conserved-Hopf instability~\cite[Suppl., eq.~(38)]{frohoff2023universal} with constant mobilities.
We assume that $K$ is diagonalizable over $\mathbb R$ with positive eigenvalues.
As in \autoref{sec:setup}, we set
\[
\lambda:=\tfrac12\operatorname{tr}(M-\varepsilon^2K),\qquad J:=M-\varepsilon^2K-\lambda I,\qquad \omega^2:=\det J,
\]
so that $\operatorname{tr}J=0$ and the first mode has the eigenvalues $\varepsilon^2(\lambda\pm i\omega)$ when $\omega^2>0$.
For~\eqref{eq:gen-MK}, condition~\eqref{eq:H} reads $\det\bigl(J-(m^2-1)\varepsilon^2K\bigr)>0$ for all $m\ge1$, and it holds for every $\varepsilon>0$ if and only if
\begin{equation}\label{eq:Hgen}
\det(J-\delta K)>0\quad\text{for all } \delta\ge0 .
\end{equation}
We take right and left eigenvectors $q$ and $p$ of $J$ for the eigenvalue $i\omega$ with $pq=1$, and we set
\begin{equation}\label{eq:Theta}
\gamma:=-3\Re\,p\,c(q,q,\bar q),\qquad
\Theta:=-\frac{2\Im\bigl(p\,b(q,q)\cdot p\,b(q,\bar q)\bigr)}{3\gamma\omega}\quad(\gamma\ne0).
\end{equation}
The number $\gamma$ is the cubic self-interaction of the critical mode~\cite{ozersengultiryakioglu2026}.
The sign of $\gamma$ and the value of $\Theta$ do not depend on the choice of $q$ (\autoref{sec:pf-general}).

\begin{theorem}[Long-wave law for general conserved-Hopf systems]\label{thm:general}
Let $\mathcal K$ be a compact set of coefficients $(J,K,b,c)$ as above, satisfying~\eqref{eq:Hgen} and $\gamma\ne0$, so that $\omega$ and $\abs\gamma$ are bounded away from zero on $\mathcal K$.
Then, for every $\varepsilon>0$, \autoref{thm:reduction} holds for~\eqref{eq:gen-MK}, with $H^4\times H^3$ taken in fields in which $K$ is diagonal.
There are $\varepsilon_1>0$, $C>0$ and functions $\Theta_1(\varepsilon)$, $\Theta_2(\varepsilon)$ of the coefficients with $\abs{\Theta_1+1/6}\le C\varepsilon^2$ and $\abs{\Theta_2+1/4}\le C\varepsilon^2$ on $\mathcal K$, such that for $0<\varepsilon<\varepsilon_1$ the following hold on $\mathcal K$.
\begin{enumerate}[label=(\alph*)]
\item If $\gamma<0$, then the conclusion of \autoref{thm:longwave} holds with $\theta$, $\theta_1$, $\theta_2$ replaced by $\Theta$, $\Theta_1$, $\Theta_2$.
\item If $\gamma>0$, then the parameters lie in
\begin{enumerate}[label=(\roman*),nosep]
\item Region~II (jump) if $\Theta>\Theta_1(\varepsilon)$,
\item Region~III (jump) if $\Theta_2(\varepsilon)<\Theta<\Theta_1(\varepsilon)$,
\item Region~IV (continuous, stable standing waves) if $\Theta<\Theta_2(\varepsilon)$.
\end{enumerate}
\end{enumerate}
\end{theorem}

\begin{remark}[On \autoref{thm:general}]\label{rem:general}\headbreak
\begin{enumerate}[label=(\alph*)]
\item
The cubic contribution to $\Re\zeta$ is $\varepsilon^2\gamma$.
At leading order the quadratic contribution is $6\gamma\Theta\varepsilon^2$, and the quadratic contributions cancel in $\Re(\zeta-\xi)$ (\autoref{prop:general}).
These identities rest on the quadratic scaling $m^2\varepsilon^2\omega$ of the linear frequency of mode $m$ (\autoref{rem:dispersion}).
\item
For $b=0$ the quadratic contributions vanish, so $\xi=2\zeta$ for every $\varepsilon>0$ and standing waves are unstable, as at zero means (\autoref{prop:zeromeans}).
This relation and a subcritical onset through the second harmonic are known for long-wave oscillatory convection~\cite{pismen1988selection,shklyaev2017longwave}.
\item
For system~\eqref{eq:nrch}, with $q$ of~\eqref{eq:q}, $\gamma=-3\alpha P<0$ and $\Theta=\theta$.
\end{enumerate}
\end{remark}

\emph{Brauns--Marchetti model.}
The model of~\cite[eq.~(1)]{brauns2024nonreciprocal} is~\eqref{eq:nrch} without $\varphi_2^3$ and with $\kappa=\rho=0$ and $\sigma_1=1$,
\[
\begin{aligned}
\partial_t\varphi_1&=\partial_x^2\bigl(-\varphi_1+\varphi_1^3-\partial_x^2\varphi_1-\alpha\varphi_2\bigr),\\
\partial_t\varphi_2&=\partial_x^2\bigl(-\sigma_2\varphi_2+\alpha\varphi_1\bigr).
\end{aligned}
\]
Since $\kappa=0$, \autoref{thm:reduction} does not apply, so~\eqref{eq:nf} is formal for this model, with the coefficients given by~\eqref{eq:hg} and~\eqref{eq:zetaxi}.

\begin{proposition}\label{prop:bm}
For the model of~\cite{brauns2024nonreciprocal}, assume~\eqref{eq:H}.
Then $\eta\ge0$, and the coefficients of~\eqref{eq:nf} satisfy the following.
\begin{enumerate}[label=(\alph*)]
\item There is $\varepsilon_1>0$ such that for $0<\varepsilon<\varepsilon_1$ they lie in Region~V (continuous, stable traveling waves) if $\alpha^2>\eta(\eta+12\bar\varphi_1^2)$ and in Region~VI or~I or on their common boundary (jump) if $\alpha^2<\eta(\eta+12\bar\varphi_1^2)$.
\item Fix $\alpha$ and $\bar\varphi_1\ne0$.
There are $c_0,\omega_0>0$ such that for $0<\omega<\omega_0$ and $0<\varepsilon<c_0\,\omega$ they lie in Region~II or~I or on their common boundary (jump).
In particular there is no standing wave window.
\end{enumerate}
\end{proposition}

We prove it in \autoref{sec:pf-bm} and test~(a) in \autoref{sec:numerics}.

\section{Numerical verification}\label{sec:numerics}

We integrate~\eqref{eq:nrch} with a pseudo-spectral scheme and compare the late-time state with the prediction of \autoref{thm:reduction}(b) (\autoref{tab:verify}).
At every tested point the observed transition is the predicted one.
The scheme, the parameters, the amplitudes and the states after the jumps are in \autoref{app:supp}.

\emph{Continuous transitions.}
The predicted and the observed amplitudes of a traveling wave (Q1) agree within $2\%$ (\autoref{tab:lw}).
The deviation between the predicted and the observed amplitudes of a standing wave shrinks as $\lambda$ decreases (\autoref{tab:amp}).

\emph{Jumps.}
In Regions~I and~VI the solution jumps to a large-amplitude state (\autoref{tab:lw}, \autoref{fig:hyst}).
All five predicted jumps show hysteresis (Sections~\ref{sec:num-jump} and~\ref{sec:num-bm}).

\emph{Long-wave law.}
At $\varepsilon=0.1$ the region boundaries near the runs lie within $4\%$ in $\nu$ of their limits as $\varepsilon\to0$, drawn in \autoref{fig:longwave}.

\emph{Standing wave window.}
As \autoref{thm:window}(a) predicts, a mixed initial state selects the standing wave at $W=0.85\,W_1$ and the traveling wave at $W=1.15\,W_1$ and $1.35\,W_1$, at each tested $\varepsilon$ (\autoref{tab:window}).

\emph{Brauns--Marchetti model.}
As \autoref{prop:bm}(a) predicts, the transition is continuous at one tested point and a jump at the other two (\autoref{sec:num-bm}).

\section{Discussion}\label{sec:discussion}

(a) \emph{Jumps, hysteresis and large-amplitude states.}
In the long-wave limit a jump requires the driver to have the larger weighted mean, and unequal spinodal parameters or a reciprocal coupling (\autoref{cor:jump}).
In a jump the reduction gives no information about which state the solution reaches.
In our simulations every predicted jump shows hysteresis (\autoref{sec:numerics}).
At one tested point a large-amplitude stationary state coexists with the predicted standing wave, and the state reached depends on the initial data (\autoref{sec:num-range}).

(b) \emph{Open problems.}
\begin{enumerate}[label=(\roman*)]
\item
Near the zero-frequency line \eqref{eq:nrch} has a stable small-amplitude standing wave in the window of \autoref{thm:window}(a).
We do not know whether such a window exists for the general system~\eqref{eq:gen-MK}.
\item
On the zero-frequency line the Hopf pair merges into a double zero eigenvalue.
Our results exclude the strip $\omega\le\varepsilon/c_0$ along that line (\autoref{thm:window}), where $\varepsilon^2/\omega^2$ is not small and the expansion of \autoref{lem:layer} does not apply.
There the Hopf normal form gives way to the $O(2)$ Takens--Bogdanov normal form~\cite{dangelmayr1987takens}.
\item
Our results are for constant mobilities.
For nonconstant mobilities~\cite{hsia2010bifurcation,liu2012dynamic} we expect the thresholds $-1/6$ and $-1/4$ of \autoref{thm:general} to depend on the mobility.
\item
In the Brauns--Marchetti model ($\kappa=0$) the principal part of the linearization is degenerate, which violates~\cite[Assumption~2.2]{ozersengultiryakioglu2026}.
Extending the reduction to this model is open (see also~\cite{fang2026geometry}).
\end{enumerate}

\section{Coefficients and proofs}\label{sec:proofs}

We prove \autoref{lem:pes} and then the theorems and the corollary of \autoref{sec:results}, in the order in which they are stated.
\autoref{sec:pf-coefficients} gives the coefficients of~\eqref{eq:nf} in closed form for the proofs that follow.

\subsection{Proof of \autoref{lem:pes}}\label{sec:pf-pes}

We write $\delta_m:=(m^2-1)\varepsilon^2$.
By~\eqref{eq:Sm} and $\tr J=0$,
\[
\tr S_m=m^2\varepsilon^2\bigl(2\lambda-(1+\kappa)\delta_m\bigr),\qquad
\det S_m=m^4\varepsilon^4\bigl[f_m-(1+\kappa)\delta_m\lambda+\lambda^2\bigr],
\]
with $f_m$ of~\eqref{eq:fm}.
We have $f_m=f(\delta_m)$, where
\begin{equation}\label{eq:f}
f(\delta):=\det\bigl(J-\delta\operatorname{diag}(1,\kappa)\bigr)=\omega^2+\eta(1-\kappa)\delta+\kappa\delta^2.
\end{equation}

Assume~\eqref{eq:H}.
Then $\det S_m>0$ for $\lambda\le0$ and all $m\ge1$.
Also $\tr S_m\le0$ for $\lambda\le0$, with equality only for $m=\pm1$ at $\lambda=0$.
So every block is stable for $\lambda<0$, and at $\lambda=0$ only the blocks $m=\pm1$ are not, with the nonreal eigenvalues $\varepsilon^2(\lambda\pm i\omega)$ of \autoref{sec:setup}, since $\omega^2=f_1>0$.

For $m\ge2$ the eigenvalues of $S_m$ are $m^2\varepsilon^2(\lambda+\mu)$, where $\mu$ is an eigenvalue of $J-\delta_m\operatorname{diag}(1,\kappa)$ and $\Re\mu<0$.
Divided by $\delta_m$ this matrix tends to $-\operatorname{diag}(1,\kappa)$ as $m\to\infty$, so $\mu/\delta_m$ tends to $-1$ or $-\kappa$, and $\Re\mu\to-\infty$ since $\kappa>0$.
Hence $\sup_{m\ge2}\Re\mu<0$, which gives the gap for small $\abs\lambda$.

Conversely, let~\eqref{eq:H} fail, so $f_m\le0$ for some $m\ge1$.
Then $\det S_m\le0$ at $\lambda=0$, so $S_m$ has a real eigenvalue, positive if $f_m<0$ and zero if $f_m=0$.
So the homogeneous state does not lose stability through a nonreal first-mode pair alone.
If $f_m<0$, the positive eigenvalue persists for small $\lambda<0$.
Since $\kappa>0$, $f$ is bounded below on $\delta\ge0$, so $\det S_m>0$ for all $m$ when $\lambda<0$ and $\lambda^2>-\inf f$, and the homogeneous state is stable for these $\lambda$.
For $\lambda<0$ every block has $\tr S_m<0$, so no block has a purely imaginary pair, and the first instability is stationary.

For (b), a stiff driver has $\eta(1-\kappa)\delta_m\ge0$, so $f_m\ge f_1=\omega^2$, and~\eqref{eq:H} holds if and only if $\omega^2>0$.
For a soft driver the minimum of $f(\delta)$ over $\delta\ge0$ is $\omega^2-\omega_c^2$, attained at $\delta_*=\abs\eta\abs{1-\kappa}/(2\kappa)>0$.
As $\varepsilon$ runs over $(0,\infty)$ and $m$ over $m\ge2$, $\delta_m=(m^2-1)\varepsilon^2$ takes every positive value, $\delta_*$ included.
So~\eqref{eq:H} holds for every $\varepsilon>0$ if and only if $\omega^2>\omega_c^2$.
\qed

\subsection{Proof of \autoref{thm:reduction}(a)}\label{sec:pf-cov}

\cite{ozersengultiryakioglu2026} works with $2\pi$-periodic functions.
The rescaling $x\mapsto\varepsilon x$ makes our problem $2\pi$-periodic and multiplies every $\partial_x^k$ by $\varepsilon^k$.

\emph{Change of variables.}

We set $u:=u_1$.
Since $u_2$ has zero mean, it has a unique $\ell$-periodic primitive $w$ of zero mean, so $w_x=u_2$.
Substituting into~\eqref{eq:dev} and integrating the second equation once in $x$, with the integration constant set to zero since $w$ has zero mean, gives
\begin{equation}\label{eq:uw}
\begin{aligned}
u_t&=-a_1u_{xx}-u_{xxxx}-P\,w_{xxx}+\partial_x^2\bigl(3\bar\varphi_1u^2+u^3\bigr),\\
w_t&=-a_2w_{xx}-\kappa\,w_{xxxx}-(\rho-\alpha)\,u_x+\partial_x\bigl(3\bar\varphi_2w_x^2+w_x^3\bigr).
\end{aligned}
\end{equation}
This is the $O(2)$-equivariant form of~\cite{ozersengultiryakioglu2026}.
The reflection $\varphi_i(x)\mapsto\varphi_i(-x)$ of~\eqref{eq:nrch} becomes $(u,w)(x)\mapsto(u(-x),-w(-x))$, the representation assumed there.

The phase space is $\dot L^2\times\dot L^2$, the pairs of zero-mean $\ell$-periodic functions, with the linear part defined on $\dot H^4\times\dot H^4$.
The symbol of the linear part of~\eqref{eq:uw} at wavenumber $m\varepsilon$ is
\begin{equation}\label{eq:Mm}
M_m=D_m^{-1}S_mD_m,
\end{equation}
with $S_m$ from~\eqref{eq:Sm} and $D_m=\operatorname{diag}(1,im\varepsilon)$, because $(\hat\varphi_1,\hat\varphi_2)=D_m(\hat u,\hat w)$.
Hence the spectrum consists of the eigenvalues of the blocks $M_m$, $m\ne0$, which are those of $S_m$.

\emph{Linear part.}
We write $L$ for the linear part of~\eqref{eq:uw}.
Its principal part $\operatorname{diag}(-1,-\kappa)\partial_x^4$ is diagonal and nondegenerate, and $\lambda$ enters only through $a_1,a_2$, at order $2\le3$~\cite[Assumption~2.2]{ozersengultiryakioglu2026}.

\emph{Nonlinearity.}
The nonlinearity $G$ of~\eqref{eq:uw} is a differential polynomial whose components are total derivatives, so the zero-mean space is invariant.
It loses $r_G=2\le3$ derivatives, the highest factors being $u_{xx}$ and $w_{xx}$.
Since~\eqref{eq:uw} is $O(2)$-equivariant and so is $L$, so is $G$.
By~\cite[Lemma~2.6]{ozersengultiryakioglu2026} this is the parity condition of~\cite[Assumption~2.4]{ozersengultiryakioglu2026}.

\emph{Center manifold.}
By \autoref{lem:pes} and~\eqref{eq:Mm} the Hopf assumptions of~\cite[Assumption~2.9]{ozersengultiryakioglu2026} hold at $\lambda=0$ with $m_c=1$, so~\cite[Thms.~3.1 and~3.2]{ozersengultiryakioglu2026} apply.
The result is a four-dimensional, locally attracting, $O(2)$-equivariant center manifold in $\dot H^4\times\dot H^4$ on which the flow is~\eqref{eq:nf} up to $O(\abs\lambda\abs{(A,B)}^3+\abs{(A,B)}^5)$.
The attraction is exponential~\cite[Thm.~3.23]{haragus2010local}.
Since $u_2=w_x$ and $\partial_x\colon\dot H^4\to\dot H^3$ is an isomorphism, the attraction in $H^4\times H^3$ of~(a) follows.
\qed

\subsection{Proof of \autoref{thm:reduction}(b)}

\emph{Waves and stability in the manifold.}
By~(a), the waves of~(b) and their stability within the manifold in the regions of \autoref{tab:regions} are those of~\cite[Sec.~3]{ozersengultiryakioglu2026}, after~\cite{vangils1986hopf,crawford1991symmetry}.
Uniqueness up to symmetry is part of the equivariant Hopf theorem~\cite{golubitsky2012singularities}.

\emph{Stability in the full space.}
In the variables of~\eqref{eq:uw} the operator $-L$ is sectorial in $X=\dot H^1\times\dot H^1$ with $X^{3/4}=\dot H^4\times\dot H^4$, by the form of $L$ above~\cite[Thms.~1.3.2 and~1.4.8]{henry1981}, and $-\lambda\partial_x^2$ and $G$ are smooth from $X^{3/4}$ to $X$.
The invariant manifold of~\cite[Thm.~6.2.1]{henry1981} is built with a cutoff whose radius is uniform for small $\abs\lambda$ (\autoref{lem:pes}), and we take $\lambda_0$ so small that the waves lie inside it, hence on that manifold.
So a wave is orbitally asymptotically stable in $\dot H^4\times\dot H^4$ if it is so within the manifold, and unstable if it is unstable there~\cite[Thm.~6.1.4 and Cor.~6.1.5]{henry1981}.
By $\partial_x\colon\dot H^4\to\dot H^3$ this is the claim in $H^4\times H^3$.
\qed

\subsection{Closed-form coefficients}\label{sec:pf-coefficients}

With $q=(q_1,q_2) = (P,i\omega-\eta)$ of~\eqref{eq:q}, the left eigenvector of $J$ for $i\omega$ with $pq=1$ is
\begin{equation}\label{eq:p}
p:=\frac{(i\omega+\eta,\ P)}{2i\omega P}.
\end{equation}
By~\eqref{eq:Sm}, we set
\begin{equation}\label{eq:J2}
J_2:=\frac{S_2}{4\varepsilon^2}\Big|_{\lambda=0}=J-3\varepsilon^2\operatorname{diag}(1,\kappa).
\end{equation}

We write
\begin{equation}\label{eq:bc}
b(v,z):=(3\bar\varphi_1v_1z_1,\ 3\bar\varphi_2v_2z_2)^T,\qquad
c(v,z,y):=(v_1z_1y_1,\ v_2z_2y_2)^T
\end{equation}
for the symmetric bilinear and trilinear maps of the quadratic and cubic nonlinearities, and set
\begin{equation}\label{eq:hg}
h:=-4\,(2i\omega I-4J_2)^{-1}b(q,q),\qquad
g:=2\,J_2^{-1}b(q,\bar q).
\end{equation}
Both inverses exist, since the eigenvalues of $J_2$ have negative real parts (\autoref{lem:pes}(a)).

\begin{proposition}[Closed-form coefficients]\label{prop:coefficients}
The coefficients $\zeta$ and $\xi$ of \autoref{thm:reduction} are
\begin{equation}\label{eq:zetaxi}
\begin{aligned}
\zeta&=\zeta_c+\zeta_q,&\qquad \zeta_c&:=-3\varepsilon^2\,p\,c(q,q,\bar q),&\qquad \zeta_q&:=-2\varepsilon^2\,p\,b(\bar q,h),\\
\xi&=\xi_c+\xi_q,&\qquad \xi_c&:=-6\varepsilon^2\,p\,c(q,q,\bar q),&\qquad \xi_q&:=-2\varepsilon^2\,p\,b(q,g).
\end{aligned}
\end{equation}
\end{proposition}

\begin{proof}
Let $u_c:=e^{i\varepsilon x}(Aq+B\bar q)+\text{c.c.}$ be the leading part of~\eqref{eq:expansion}.
Then
\[
\partial_x^2\,b(u_c,u_c)=-4\varepsilon^2e^{2i\varepsilon x}\bigl(A^2\,b(q,q)+2AB\,b(q,\bar q)+B^2\,b(\bar q,\bar q)\bigr)+\text{c.c.},
\]
since the products of wavenumber $0$ are annihilated by $\partial_x^2$.
We seek the second-order part of~\eqref{eq:expansion} in the form $\Phi=e^{2i\varepsilon x}\bigl(hA^2+gAB+\bar hB^2\bigr)+\text{c.c.}$
At second order and at $e^{2i\varepsilon x}$, equation~\eqref{eq:dev} reads $\partial_t\Phi=S_2\Phi+\partial_x^2\,b(u_c,u_c)$, with $S_2=4\varepsilon^2J_2$ at $\lambda=0$ by~\eqref{eq:J2}.
Since $\dot A=i\omega\varepsilon^2A$ and $\dot B=-i\omega\varepsilon^2B$ to first order by~\eqref{eq:nf}, the coefficients of $A^2$ and $AB$ give
\[
(2i\omega I-4J_2)\,h=-4\,b(q,q),\qquad J_2\,g=2\,b(q,\bar q),
\]
which is~\eqref{eq:hg}.

At third order and at $e^{i\varepsilon x}$, the nonlinearity of~\eqref{eq:dev} is
\[
\begin{aligned}
\partial_x^2\bigl[2\,b(u_c,\Phi)+c(u_c,u_c,u_c)\bigr]
=-\varepsilon^2e^{i\varepsilon x}\Bigl[&A\abs A^2\bigl(3\,c(q,q,\bar q)+2\,b(\bar q,h)\bigr)\\
&+A\abs B^2\bigl(6\,c(q,q,\bar q)+2\,b(q,g)\bigr)+\dots\Bigr],
\end{aligned}
\]
where the dots are the monomials that do not enter the equation for $A$ in~\eqref{eq:nf}.
Applying $p$ to the coefficients of $A\abs A^2$ and $A\abs B^2$ gives~\eqref{eq:zetaxi}.
\end{proof}

We call $\zeta_c,\xi_c$ the \textbf{cubic contributions} and $\zeta_q,\xi_q$ the \textbf{quadratic contributions}.
The cubic contributions act on the critical mode directly.
The quadratic contributions act through the second harmonic and vanish at zero means.

\begin{proposition}[Cubic and quadratic contributions]\label{prop:contributions}
The cubic contributions are exact and are given by
\begin{equation}\label{eq:cubic}
\Re\zeta_c=-3\alpha P\varepsilon^2,\qquad
\Im\zeta_c=\frac{3\eta\rho P}{\omega}\,\varepsilon^2,\qquad
\xi_c=2\zeta_c.
\end{equation}
The quadratic contributions satisfy, as $\varepsilon\to0$ at fixed $\omega>0$,
\begin{equation}\label{eq:quadratic}
\Re\zeta_q=6\theta\,\Re\zeta_c+O(\varepsilon^4),\qquad\Re\xi_q=\Re\zeta_q+O(\varepsilon^4),
\end{equation}
with $\theta$ of~\eqref{eq:theta}.
\end{proposition}

\begin{proof}
\emph{Cubic contributions.}
Since $\abs{q_2}^2=\eta^2+\omega^2=r^2$, we have $c(q,q,\bar q)=\bigl(P^3,\ (i\omega-\eta)\,r^2\bigr)^T$.
With $P^2+r^2=2\alpha P$ and $P^2-r^2=2\rho P$ this gives $p\,c(q,q,\bar q)=\alpha P-i\eta\rho P/\omega$, which is~\eqref{eq:cubic}.

\emph{Quadratic contributions.}
By~\eqref{eq:hg}, $h$ and $g$ are rational functions of $\varepsilon^2$ with the denominators
\begin{equation}\label{eq:dets}
\begin{aligned}
\det(2i\omega I-4J_2)&=12\omega^2+48\eta(1-\kappa)\varepsilon^2+24i(1+\kappa)\omega\varepsilon^2+144\kappa\varepsilon^4,\\
\det J_2&=\omega^2+3\eta(1-\kappa)\varepsilon^2+9\kappa\varepsilon^4.
\end{aligned}
\end{equation}
Both are nonzero at $\varepsilon=0$, so $h=h_0+O(\varepsilon^2)$ and $g=g_0+O(\varepsilon^2)$, with $h_0$ and $g_0$ their values at $\varepsilon=0$.
By~\eqref{eq:zetaxi}, $\zeta_q=-2\varepsilon^2\,p\,b(\bar q,h_0)+O(\varepsilon^4)$ and $\xi_q=-2\varepsilon^2\,p\,b(q,g_0)+O(\varepsilon^4)$.
Since $J_2=J$ at $\varepsilon=0$, we have $h_0=-4\,(2i\omega I-4J)^{-1}b(q,q)$ and $g_0=2\,J^{-1}b(q,\bar q)$, with $Jq=i\omega q$ and $J\bar q=-i\omega\bar q$.
We write $b(q,q)=z_1q+z_2\bar q$ with $z_1=p\,b(q,q)$ and $\bar z_2=p\,b(\bar q,\bar q)$, and $b(q,\bar q)=z_3q+\bar z_3\bar q$ with $z_3=p\,b(q,\bar q)$, since $b(q,\bar q)$ is real.
Then
\[
h_0=-\frac{2i}\omega\Bigl(z_1q-\frac{z_2}3\bar q\Bigr),\qquad
g_0=-\frac{2i}\omega\bigl(z_3q-\bar z_3\bar q\bigr),
\]
so
\begin{equation}\label{eq:pb}
\Re\,p\,b(\bar q,h_0)=\Re\,p\,b(q,g_0)=\frac2\omega\,\Im(z_1z_3).
\end{equation}

By bilinearity, $p\,b\bigl(q,b(q,\bar q)\bigr)=z_1z_3+\abs{z_3}^2$.
Since $b$ acts componentwise, this and~\eqref{eq:p} give
\[
\Im(z_1z_3)=\Im\,p\,b\bigl(q,b(q,\bar q)\bigr)=9\,\Im\,p\,\bigl(\bar\varphi_1^2P^3,\ \bar\varphi_2^2(i\omega-\eta)\,r^2\bigr)^T
=-\frac{9\eta}{2\omega}\bigl(P^2\bar\varphi_1^2-r^2\bar\varphi_2^2\bigr).
\]
By~\eqref{eq:n}, \eqref{eq:Pr} and~\eqref{eq:theta}, the right side is $\tfrac92\alpha P\omega\,\theta$, which gives~\eqref{eq:quadratic} by~\eqref{eq:cubic}.
\end{proof}

\begin{remark}[Dispersion and the quadratic contributions]\label{rem:dispersion}
By~\eqref{eq:Sm}, at $\lambda=0$ the eigenvalues of $S_m$ are $\pm i\varpi_m+O(\varepsilon^4)$, where $\varpi_m:=m^2\varepsilon^2\omega$.
So the $q$-components of $h$ and $g$ of~\eqref{eq:hg} carry the factors $1/\bigl(2\varpi_1-\varpi_2\bigr)$ and $2/\bigl(0-\varpi_2\bigr)$ at leading order.
The two factors are equal since $\varpi_2=4\varpi_1$, which comes from the factor $\partial_x^2$ of the conservation laws.
This gives $\Re\zeta_q=\Re\xi_q$ at leading order.
At the next order they differ, and near the zero-frequency line the difference gives the standing wave window (\autoref{lem:layer}).
\end{remark}

\subsection{Proof of \autoref{thm:longwave}}\label{sec:pf-longwave}

We apply \autoref{tab:regions} to~\eqref{eq:lw}, which gives (a)--(c) with $\theta_1(\varepsilon)$ and $\theta_2(\varepsilon)$ the sign changes of $\Re\zeta$ and $\Re(\zeta+\xi)$.
By~\eqref{eq:zetaxi}, \eqref{eq:hg} and~\eqref{eq:dets}, the $O(\varepsilon^4)$ terms of~\eqref{eq:lw} are $\varepsilon^4$ times rational functions of $\varepsilon^2$ and the parameters whose denominators do not vanish at $\varepsilon=0$.
So these functions are bounded for $\omega\in[\omega_1,\omega_2]$ and small $\varepsilon$, and $\alpha P\ge P^2/2$, which gives $\varepsilon_1$ and $C$.
\qed

\subsection{Proof of \autoref{thm:window}}\label{sec:pf-layer}

In this subsection $\omega$ is a parameter in place of $\alpha$, so $\alpha$ and $\rho$ are functions of $\omega$, $\eta$ and $P$ by~\eqref{eq:Pr} and~\eqref{eq:omega}.

\begin{lemma}[Uniform expansion]\label{lem:layer}
We write
\[
\tau:=\frac{\varepsilon^2}{\omega^2},\qquad y:=\omega^2.
\]
The functions $\Re\zeta/\tau$, $\Re(\zeta+\xi)/\tau$ and $\Re(\zeta-\xi)/\tau$ extend analytically in $(\tau,y,\eta,P,\bar\varphi_1,\bar\varphi_2,\kappa)$ to a neighborhood of the set $\tau=y=0$ and satisfy
\begin{align*}
\Re\zeta/\tau&=\beta+O(y+\tau),\\
\Re(\zeta+\xi)/\tau&=2\beta+O(y+\tau),\\
\Re(\zeta-\xi)/\tau&=\chi\bigl(y-W_*^2\,\tau+O(y^2+\tau^2)\bigr).
\end{align*}
The constants are
\[
\chi:=\tfrac32(P^2+\eta^2)>0,\qquad\beta:=-6\chi\,s\eta^2\nu_0.
\]
\end{lemma}

\begin{proof}[Proof of \autoref{lem:layer}]
Since $\varepsilon^2=\tau y$, the coefficients of $\tau$ are $y$ times those of $\varepsilon^2$ in~\eqref{eq:lw},
\[
\renewcommand{\arraystretch}{1.3}
\begin{array}{ll}
\toprule
 & \text{coefficient of }\tau\\
\midrule
\Re\zeta & -3\alpha P\,(y+6\theta y)=\beta+O(y)\\
\Re(\zeta+\xi) & -9\alpha P\,(y+4\theta y)=2\beta+O(y)\\
\Re(\zeta-\xi) & 3\alpha P\,y=\chi y+O(y^2)\\
\bottomrule
\end{array}
\]
The last forms use $3\alpha P=\chi+\tfrac32y$, by $P^2+r^2=2\alpha P$ and $r^2=\eta^2+y$, and $\theta y=-r\eta\nu$, which equals $s\eta^2\nu_0$ at $y=0$.
At $y=0$ the coefficient of $\tau^2$ in $\Re(\zeta-\xi)$, computed in \autoref{app:tau2}, is
\[
-6\eta^2\bigl(P\bar\varphi_1+\eta\bar\varphi_2\bigr)\bigl(P(\kappa+7)\bar\varphi_1+\eta(7\kappa+1)\bar\varphi_2\bigr)=-W_*^2\,\chi .
\]
The equality follows from~\eqref{eq:n0}, which gives $P\bar\varphi_1=\sqrt{\abs\eta\chi/3}\,n_1$ and $\eta\bar\varphi_2=-s\sqrt{\abs\eta\chi/3}\,n_2$.
The table and the coefficient of $\tau^2$ give the three expansions.

It remains to show that these functions are analytic, first in $(\tau,\omega,\eta,P,\bar\varphi_1,\bar\varphi_2,\kappa)$ on a neighborhood of the set $\tau=\omega=0$ and then with $y=\omega^2$ in place of $\omega$.
With $\varepsilon^2=\tau\omega^2$ and $\rho-\alpha=-(\eta^2+\omega^2)/P$, by~\eqref{eq:Pr} and~\eqref{eq:omega}, $J_2$ is analytic and even in $\omega$.
Both determinants in~\eqref{eq:dets} are $\omega^2$ times polynomials that equal $12$ and $1$ at $\tau=\omega=0$.
So $\omega^2h$, $\omega^2g$ and $\omega p$ are analytic, by~\eqref{eq:hg} and~\eqref{eq:p}.
By~\eqref{eq:zetaxi},
\[
\zeta=-\tau\,p\bigl(3\omega^2c(q,q,\bar q)+2\,b(\bar q,\omega^2h)\bigr),\qquad
\xi=-\tau\,p\bigl(6\omega^2c(q,q,\bar q)+2\,b(q,\omega^2g)\bigr),
\]
so $\omega\zeta/\tau$ and $\omega\xi/\tau$ are analytic.
The change $\omega\mapsto-\omega$ at fixed $\tau$ replaces $q$, $p$ and $h$ by their complex conjugates and leaves $J_2$ and $g$ unchanged, so it conjugates $\zeta$ and $\xi$.
Hence $\omega\Re\zeta/\tau$ and $\omega\Re\xi/\tau$ are odd in $\omega$, so $\Re\zeta/\tau$ and $\Re\xi/\tau$ are analytic and even in $\omega$, and so analytic in $y$.
\end{proof}

\begin{proof}[Proof of \autoref{thm:window}]
(a) Stiff driver. Here~\eqref{eq:H} holds by \autoref{lem:pes}(b), since $\omega>0$.
By \autoref{lem:layer}, $F:=\Re(\zeta-\xi)/(\chi\tau)$ is analytic and $F=y-W_*^2\tau+O(y^2+\tau^2)$.
The lemma also gives, for small $\tau$ and $y$, that $\Re\zeta$ and $\Re(\zeta+\xi)$ have the sign of $\beta$, since $\nu_0\ne0$, and that $\Re(\zeta-\xi)$ has the sign of $F$.
For small $y$, $\theta=-r\eta\nu/\omega^2$ has the sign of $s\nu_0$, that is, of $-\beta$.

If $S<0$, both leading terms of $F$ are positive, so $F>0$ for small $\tau$ and $y$.
We have $S=4(1+\kappa)(n_1-sn_2)^2+3(1-\kappa)\nu_0$, and $s(1-\kappa)\le0$ for a stiff driver, so the last term is $-3\abs{1-\kappa}\,s\nu_0$.
Hence $S<0$ gives $s\nu_0>0$, that is, $\beta<0$, so $\theta>0$ and Region~V holds.

If $S>0$, we put $\tau=\varepsilon/W$ and $y=\varepsilon W$ in the expansion of $F$ and obtain
\[
\tilde F(\varepsilon,W):=\frac1\varepsilon\,F\Bigl(\frac\varepsilon W,\ \varepsilon W\Bigr)=W-\frac{W_*^2}{W}+O\bigl(\varepsilon(W^2+W^{-2})\bigr).
\]
By \autoref{lem:layer}, $\partial_yF>0$ and $\partial_\tau F<0$ for $0<\tau<c_1^2$ and $0<y<\hat\omega^2$ with some $c_1,\hat\omega>0$, so there $\partial_W\tilde F=\partial_yF-W^{-2}\partial_\tau F>0$.
At fixed $\varepsilon>0$ this set is the interval $\varepsilon/c_1^2<W<\hat\omega^2/\varepsilon$.
Since $W-W_*^2/W$ vanishes at $W_*$ with positive derivative, there is $C>0$ such that $\tilde F(\varepsilon,W_*-C\varepsilon)<0<\tilde F(\varepsilon,W_*+C\varepsilon)$ for small $\varepsilon$.
So $\tilde F(\varepsilon,\cdot)$ has exactly one zero $W_1(\varepsilon)=W_*+O(\varepsilon)$ in the interval, and $F<0$ exactly for $W<W_1(\varepsilon)$.
Hence, when $\theta>0$, Region~IV holds for $W<W_1$ and Region~V for $W>W_1$.
When $\theta<0$, these are Regions~II and~I.

We take $c_0\le c_1$ and $\omega_0\le\hat\omega$ so small that $W_1(\varepsilon)$ is defined for $0<\varepsilon<c_0\omega_0$.
Then all statements hold for $0<\tau<c_0^2$ and $0<y<\omega_0^2$, which is the range of the theorem.
By \autoref{lem:layer}, all bounds are continuous in the parameters, which gives the local uniformity.

(b) Soft driver. With $f_m$ of~\eqref{eq:fm}, and with $\delta_*>0$ and $\omega_c^2>0$ from the proof of \autoref{lem:pes}(b), we have
\[
f_m=\omega^2-\omega_c^2+\kappa(\delta_m-\delta_*)^2.
\]
We choose $m=\lceil\sqrt{\delta_*}/\varepsilon\rceil$, so $m\ge2$ for small $\varepsilon$ and $\delta_m=(m^2-1)\varepsilon^2\to\delta_*$ as $\varepsilon\to0$.
Hence $f_m\to-\omega_c^2<0$ as $(\varepsilon,\omega)\to(0,0)$, and for $c_0$ and $\omega_0$ small enough we have $f_m<0$ throughout the stated range, so~\eqref{eq:H} fails.
By the converse in the proof of \autoref{lem:pes}, the first instability is stationary.
It is at a mode $m\ge2$, since the first mode is stable for $\lambda<0$.
\end{proof}

\subsection{Proof of \autoref{cor:jump}}\label{sec:pf-jump}
(i) A jump requires $\theta<-1/6+O(\varepsilon^2)$ at fixed $\omega$ and $\theta<0$ near $\omega=0$, so $\theta<0$ in both regimes.
Since $\theta=-r\eta\nu/\omega^2$ by~\eqref{eq:theta}, the condition reads $\eta\nu>0$.
Here $\eta>0$ makes species~1 the driver, and $\nu>0$ means $\abs{n_1}>\abs{n_2}$.

(ii) Let the spinodal parameters be equal and $\rho=0$.
Then~\eqref{eq:ai}, \eqref{eq:a-eta} and~\eqref{eq:n} give
\[
2\eta+3\alpha\nu=(\kappa-1)\varepsilon^2 .
\]
By (i), a jump requires $\eta\nu>0$.
Then the two terms on the left have the same sign, so $2\abs\eta\le\abs{\kappa-1}\varepsilon^2$.
This fails for small $\varepsilon$, at fixed $\eta$ in \autoref{thm:longwave} and since $\abs\eta\to r>0$ in \autoref{thm:window}.
So no jump occurs in either regime.

Conversely, we take $\kappa\le1$, so that a driver with $\eta>0$ is stiff, and $\bar\varphi_1\ne0$.
The two cases of the statement are the rows of
\[
\renewcommand{\arraystretch}{1.3}
\begin{array}{llll}
\toprule
 & \text{parameters} & \text{means} & \eta\text{ up to }O(\varepsilon^2)\\
\midrule
\text{unequal }\sigma_i & \rho=0,\ \sigma_1-\sigma_2>3\bar\varphi_1^2 & \bar\varphi_2=0 & \tfrac12(\sigma_1-\sigma_2-3\bar\varphi_1^2)\\
\rho\ne0 & \rho>0,\ \sigma_1=\sigma_2 & 1<\dfrac{\bar\varphi_2^2}{\bar\varphi_1^2}<\dfrac{P}{\alpha-\rho} & \tfrac32(\bar\varphi_2^2-\bar\varphi_1^2)\\
\bottomrule
\end{array}
\]
In both rows $\eta>0$ for small $\varepsilon$.
We have $\nu>0$ as well, in the first row since $n_2=0$ and in the second since $(\alpha-\rho)\bar\varphi_2^2<P\bar\varphi_1^2$.
In both rows $\eta$ can be brought close to $r$, and then $\theta\to-\infty$ by~\eqref{eq:theta}, so $\theta$ lies below both thresholds.
\qed

\subsection{Proof of \autoref{thm:general}}\label{sec:pf-general}

\emph{Normal form of~\eqref{eq:gen-MK}.}
A change of fields $U=T\tilde U$ that diagonalizes $K$, the principal axis transformation of~\cite[Suppl., eq.~(43)]{frohoff2023universal}, and a rescaling of $x$, $t$ and $\ell$ bring $K$ to $\operatorname{diag}(1,\kappa)$ with $\kappa>0$, and leave the form of~\eqref{eq:gen-MK} otherwise unchanged.
Since $\operatorname{tr}J=0$ and $\det J>0$, the off-diagonal entries of $J$ have opposite signs, and $U_2\mapsto-U_2$, if needed, makes the upper one positive.
So $J$ has the form~\eqref{eq:J}, with $\eta\in\mathbb R$, $P>0$ and $\alpha>\abs\rho$.
With $a_1$, $a_2$ of~\eqref{eq:a-eta}, equation~\eqref{eq:gen-MK} reads
\begin{equation}\label{eq:gen}
\begin{aligned}
\partial_tU_1&=\partial_x^2\bigl(-a_1U_1-PU_2+N_1(U)-\partial_x^2U_1\bigr),\\
\partial_tU_2&=\partial_x^2\bigl(-a_2U_2-(\rho-\alpha)U_1+N_2(U)-\kappa\,\partial_x^2U_2\bigr),
\end{aligned}
\end{equation}
which is~\cite[eq.~(3)]{frohoff2023universal}.
Since~\eqref{eq:gen} has the linear part of~\eqref{eq:nrch}, \autoref{lem:pes} holds for it as well.

The change of variables of \autoref{sec:pf-cov} turns~\eqref{eq:gen} into~\eqref{eq:uw} with the $O(2)$-equivariant nonlinearity $G=\bigl(\partial_x^2N_1(u,w_x),\ \partial_xN_2(u,w_x)\bigr)$, whose components are total derivatives.
The reduction of~\cite[Thms.~3.1 and~3.2]{ozersengultiryakioglu2026} allows the loss of up to three derivatives in $G$, so the proof of \autoref{thm:reduction} applies unchanged, with the right and left eigenvectors $q$ of~\eqref{eq:q} and $p$ of~\eqref{eq:p}.
Its space $H^4\times H^3$ is that of the fields of~\eqref{eq:gen}.

\begin{proposition}[Closed-form coefficients, general nonlinearities]\label{prop:general}
For~\eqref{eq:gen} the formulas~\eqref{eq:hg} and~\eqref{eq:zetaxi} hold with the maps $b$ and $c$ of~\eqref{eq:gen}.
The cubic contributions satisfy $\xi_c=2\zeta_c$ and $\Re\zeta_c=\varepsilon^2\gamma$.
The quadratic contributions satisfy, as $\varepsilon\to0$ at fixed $\omega>0$,
\[
\Re\zeta_q=-\frac4\omega\Im\bigl(p\,b(q,q)\cdot p\,b(q,\bar q)\bigr)\,\varepsilon^2+O(\varepsilon^4)=6\gamma\Theta\,\varepsilon^2+O(\varepsilon^4),\qquad\Re\xi_q=\Re\zeta_q+O(\varepsilon^4).
\]
\end{proposition}

\begin{proof}
The proof of \autoref{prop:coefficients} uses only that the quadratic and cubic parts of the brackets are $b(U,U)$ and $c(U,U,U)$, so it gives~\eqref{eq:hg} and~\eqref{eq:zetaxi} for~\eqref{eq:gen}.
Hence $\xi_c=2\zeta_c$, and $\Re\zeta_c=-3\varepsilon^2\Re\,p\,c(q,q,\bar q)=\varepsilon^2\gamma$.

The identities~\eqref{eq:pb} use only that $b$ is a real symmetric bilinear map and $Jq=i\omega q$, so they hold for~\eqref{eq:gen}.
The remainder is $O(\varepsilon^4)$ as in that proof, since the denominators are the same.
The last equality is~\eqref{eq:Theta}.
\end{proof}

\begin{proof}[Conclusion of the proof]

The normalization above turns~\eqref{eq:gen-MK} into~\eqref{eq:gen} and leaves the sign of $\gamma$, $\Theta$ and the hypothesis unchanged, so we prove the theorem for~\eqref{eq:gen}, where the hypothesis is $\omega^2>0$ for a stiff driver and $\omega^2>\omega_c^2$ for a soft driver (\autoref{lem:pes}(b)).
This rests on three invariances.
The first is the choice of the eigenvector, $q\mapsto\mu q$ with $p\mapsto p/\mu$.
The second is the change of fields $U=T\tilde U$, which conjugates $J$ and $K$ by $T$ and replaces $q$ by $T^{-1}q$ and $p$ by $pT$.
The third is the rescaling $\tilde x=a_xx$, $\tilde t=a_tt$, $\tilde U=a_UU$, which multiplies $J$, $K$, $b$ and $c$ by $a_x^2/a_t$, $a_x^4/a_t$, $a_x^2/(a_ta_U)$ and $a_x^2/(a_ta_U^2)$.
They multiply the quantities of~\eqref{eq:Theta} by the factors
\[
\renewcommand{\arraystretch}{1.3}
\begin{array}{lccc}
\toprule
 & q\mapsto\mu q & U=T\tilde U & \text{rescaling}\\
\midrule
p\,c(q,q,\bar q) & \abs\mu^2 & 1 & a_x^2/(a_ta_U^2)\\
p\,b(q,q)\cdot p\,b(q,\bar q) & \abs\mu^2 & 1 & a_x^4/(a_t^2a_U^2)\\
\omega & 1 & 1 & a_x^2/a_t\\
\midrule
\gamma & \abs\mu^2 & 1 & a_x^2/(a_ta_U^2)\\
\Theta & 1 & 1 & 1\\
\bottomrule
\end{array}
\]
So $\gamma$ keeps its sign and $\Theta$ is unchanged.
The first two leave $\det(J-\delta K)$ unchanged, and the third turns it into $(a_x^2/a_t)^2\det(J-a_x^2\delta K)$, so~\eqref{eq:Hgen} is preserved.

By \autoref{prop:general},
\[
\Re\zeta=\varepsilon^2\gamma(1+6\Theta)+O(\varepsilon^4),\qquad
\Re(\zeta+\xi)=3\varepsilon^2\gamma(1+4\Theta)+O(\varepsilon^4),\qquad
\Re(\zeta-\xi)=-\varepsilon^2\gamma+O(\varepsilon^4).
\]
For $\gamma<0$ this is~\eqref{eq:lw} with $3\alpha P$ replaced by $-\gamma$ and $\theta$ by $\Theta$, and the proof of \autoref{thm:longwave} gives (a).
For $\gamma>0$ the same argument gives $\Theta_1(\varepsilon)=-1/6+O(\varepsilon^2)$ and $\Theta_2(\varepsilon)=-1/4+O(\varepsilon^2)$ with $\Re\zeta>0$ if and only if $\Theta>\Theta_1(\varepsilon)$ and $\Re(\zeta+\xi)>0$ if and only if $\Theta>\Theta_2(\varepsilon)$, while $\Re(\zeta-\xi)<0$.
The normalization need not be bounded on $\mathcal K$, so we obtain the uniformity in the coordinates of~\eqref{eq:gen-MK}.
The change of fields leaves $p\,c(q,q,\bar q)$, $p\,b(\bar q,h)$ and $p\,b(q,g)$ unchanged, and the rescaling and the choice of $q$ multiply the three by the same positive number.
So, up to a positive factor, $\zeta$ and $\xi$ are given by~\eqref{eq:hg} and~\eqref{eq:zetaxi} with the coefficients of~\eqref{eq:gen-MK}, with $J_2=J-3\varepsilon^2K$ and with $q=(J_{12},\,i\omega-J_{11})^T$, $p=(i\omega+J_{11},\,J_{12})/(2i\omega J_{12})$.
Here $\abs{J_{12}}\ge\omega^2/\abs{J_{21}}$, since $J_{12}J_{21}=-\omega^2-J_{11}^2$, so $J_{12}$ is bounded away from zero on $\mathcal K$.
In this form $\zeta/\varepsilon^2$ and $\xi/\varepsilon^2$ are rational functions of $\varepsilon^2$ and of the coefficients, with the denominators $J_{12}$, $\det(2i\omega I-4J_2)$ and $\det J_2$, the last two equal to $12\omega^2$ and $\omega^2$ at $\varepsilon=0$.
Since $\omega$ and $\abs\gamma$ are bounded away from zero on $\mathcal K$, the remainders are $O(\varepsilon^4)$ uniformly on $\mathcal K$, which gives $\varepsilon_1$ and $C$.
\autoref{tab:regions} gives Regions~II, III and~IV in the three cases of (b).

\end{proof}

\subsection{Proof of \autoref{prop:bm}}\label{sec:pf-bm}
At $\kappa=0$, $f_m=\omega^2+\eta(m^2-1)\varepsilon^2$, so~\eqref{eq:H} gives $\omega^2>0$ and, as $m\to\infty$, $\eta\ge0$.
Without $\varphi_2^3$ the system is~\eqref{eq:gen} with $b(U,U)=(3\bar\varphi_1U_1^2,\,0)$ and $c(U,U,U)=(U_1^3,\,0)$, and~\eqref{eq:Theta} with $q$ of~\eqref{eq:q} gives $\gamma=-\tfrac32P^2$ and $\Theta=-2\eta\bar\varphi_1^2/\omega^2$, where $P=r=\alpha$ since $\rho=0$.
The mean $\bar\varphi_2$ does not enter, since $\varphi_2$ appears linearly in both equations, so we take $\bar\varphi_2=0$.

(a) The denominators in~\eqref{eq:hg} and~\eqref{eq:zetaxi} equal $12\omega^2$ and $\omega^2$ at $\varepsilon=0$ for every $\kappa$, so the proof of \autoref{thm:general}(a) applies at $\kappa=0$.
It gives Region~V for $\Theta>\Theta_1(\varepsilon)$ and Region~VI or~I for $\Theta<\Theta_1(\varepsilon)$, with $\Theta_1=-1/6+O(\varepsilon^2)$.
Since $\omega^2=\alpha^2-\eta^2$, the condition $\Theta>-1/6$ reads $\alpha^2>\eta(\eta+12\bar\varphi_1^2)$.

(b) The proof of \autoref{lem:layer} applies unchanged, since the cubic terms do not enter the determinants in~\eqref{eq:dets}, and \texttt{uniform\_c2.py} at $c_2=0$ gives $\chi=\tfrac32P^2$, $\beta=18\eta P^2\bar\varphi_1^2$ and $W_*^2\chi=6(\kappa+7)\eta^2P^2\bar\varphi_1^2$.
So \autoref{thm:window} holds with $\theta$ replaced by $\Theta$, with $\bar\varphi_2=0$ in~\eqref{eq:n0}, and with $W_*^2$ multiplied by $(P^2+\eta^2)/P^2$, and by \autoref{rem:window}(c) it holds at fixed $\alpha$.
At $\bar\varphi_2=0$ and $\kappa=0$, \eqref{eq:n0} gives $\nu_0>0$ and $S=7n_1^2>0$, and $\Theta<0$ since $\eta\to\alpha$ as $\omega\to0$.
So \autoref{thm:window}(a)(iii) and~(iv) give Region~II or~I.
On a common boundary $\Re\zeta>0$, and standing waves are unstable, since $\Re(\zeta-\xi)>0$ in~(a) and $\Re(\zeta+\xi)>0$ in~(b), so the transition is a jump.
\qed

\appendix
\section{Details of the simulations}\label{app:supp}

This appendix gives the simulations of \autoref{sec:numerics} in full.

\begin{table}[ht]
\centering
\small
\begin{tabular}{llll}
\toprule
point & parameters & $(\bar\varphi_1,\bar\varphi_2)$ & region\\
\midrule
Q1 & \multirow{3}{*}{$\varepsilon=0.1$, $\kappa=1$, $\rho=0$, $\eta=0.6$} & $(0.3162,0)$ & V
\\
Q2 & & $(0.4637,0)$ & VI
\\
Q3 & & $(0.6325,0)$ & I
\\
\addlinespace
E & $\varepsilon=0.1$, $\kappa=0.82$, $\rho=0$, $\eta=-0.9$ & $(0.33,-0.41)$ & IV
\\
\addlinespace
S1 & \multirow{2}{*}{$\varepsilon=0.2$, $\kappa=1$, $\rho=0$, $\sigma_1=\sigma_2$} & $(0.5,0)$ & V
\\
S2 & & $(0.78,0)$ & IV
\\
\addlinespace
A1 & \multirow{2}{*}{$\varepsilon=0.2$, $\kappa=1.5$, $\rho=0.4$, $\sigma_1-\sigma_2=0.6$} & $(0.80,0.79)$ & I
\\
A2 & & $(0.31,0)$ & V
\\
\bottomrule
\end{tabular}
\caption{Named parameter points of the simulations of~\eqref{eq:nrch}, all with $\alpha=1$, and the region that \autoref{thm:reduction}(b) predicts.}
\label{tab:verify}\label{tab:runs}
\end{table}

\subsection{Scheme and diagnostics}\label{sec:num-setup}

The scheme is pseudo-spectral on $64$ grid points, with the linear part integrated exactly and the nonlinearity by fourth-order Runge--Kutta.
Unless stated otherwise, the runs start from small random data and last $12$ to $55$ linear times $1/(\varepsilon^2\abs\lambda)$ above onset and $3.75$ to $20$ below.
The random data are independent Gaussian values of standard deviation $10^{-3}$ at the grid points of both fields, with the mean removed, and each run uses one realization.
A run below onset starts from the final state of a run above onset.
At E the run at $\lambda/\varepsilon^2=0.01$ starts from the standing wave at $0.05$ and lasts $3$ linear times.
The sweeps of \autoref{fig:hyst} carry the state from step to step, add random data of standard deviation $10^{-4}$, and integrate $8000$ time units per step.
At A1 the point where the large state is lost is located by bisection in $\lambda$, with $12000$ time units per step.
In every run $\lambda$ is below the bound $\tfrac32(1+\kappa)\varepsilon^2$ on $\lambda_0$ (\autoref{sec:results}).
Doubling the grid and halving the time step from the same initial data changes $\mathcal A$ at S1 by less than $10^{-6}$.
At S2 and $\lambda/\varepsilon^2=1.25$ the same refinement leaves the standing wave amplitude unchanged to six digits.

We write $\varphi_j(x,t)=\sum_m\hat\varphi_{j,m}(t)e^{im\varepsilon x}$ and record, over the last quarter of each run,
\begin{equation}\label{eq:diag}
\mathcal A:=2\max_t\abs{\hat\varphi_{1,1}},\qquad
d:=\frac{\max_t\abs{\hat\varphi_{1,1}}-\min_t\abs{\hat\varphi_{1,1}}}{\max_t\abs{\hat\varphi_{1,1}}+\min_t\abs{\hat\varphi_{1,1}}},
\end{equation}
the amplitude of the first harmonic of $\varphi_1$ and its modulation in time.
The modulation depth $d$ measures the selection.
It is $0$ for a pure traveling wave, where $\abs{\hat\varphi_{1,1}}$ is constant, and $1$ for a pure standing wave, where $\hat\varphi_{1,1}$ vanishes twice per period.
We call a state with $d=0$ stationary when $\arg\hat\varphi_{1,1}$ is constant over the last quarter of the run, and a traveling wave otherwise.
We call a state with $d$ away from $0$ oscillatory.

\subsection{Continuous transitions}\label{sec:num-range}

At S1, S2 and E the modulation depth $d$ agrees with the selection predicted in \autoref{tab:runs} (\autoref{tab:amp}).
S2 and E both have a predicted standing wave, with a stiff driver at S2 and a soft one at E.
At S2 and E the deviation shrinks as $\lambda$ decreases, as it should near a continuous transition.
At E a large-amplitude stationary state, reached at $\lambda/\varepsilon^2=0.5$, persists at $0.1$ and $0.05$ for $12$ linear times, so it coexists there with the standing wave of \autoref{tab:amp}.

\begin{table}[ht]
\centering
\small
\begin{tabular}{lllll}
\toprule
point & $\lambda/\varepsilon^2$ & $d$ & \multicolumn{2}{c}{amplitude}\\
\cmidrule(lr){4-5}
 & & & \eqref{eq:waves} & deviation\\
\midrule
S1 & $1.25$   & $0.000$ & $0.2165$ & $-0.9\%$\\
S2 & $1.25$   & $0.999$ & $0.0818$ & $-23\%$\\
S2 & $0.625$  & $1.000$ & $0.0579$ & $-13\%$\\
S2 & $0.3125$ & $1.000$ & $0.0409$ & $-6.9\%$\\
S2 & $0.156$  & $1.000$ & $0.0289$ & $-3.6\%$\\
\addlinespace
E & $0.1$   & $1.00$ & $0.072$ & $-54\%$\\
E & $0.05$  & $1.00$ & $0.051$ & $-41\%$\\
E & $0.01$  & $1.00$ & $0.023$ & $-13\%$\\
\bottomrule
\end{tabular}
\caption{Runs at S1, S2 and E.}
\label{tab:amp}
\end{table}

\subsection{Jumps and hysteresis}\label{sec:num-jump}\label{app:jump}

\begin{figure}[ht]
\centering
\includegraphics{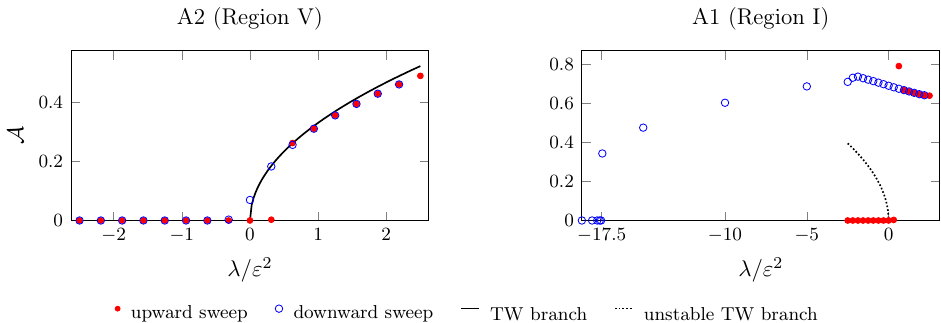}%
\caption{Sweeps of $\lambda$ through onset at A2 and A1.
Near onset a step is too short for growth from noise on the upward sweep and for decay on the downward sweep.}
\label{fig:hyst}
\end{figure}

At A1, Q3 and Q2 the predicted transition is a jump (\autoref{tab:runs}).
At A1 the solution jumps to a large-amplitude time-dependent state.
At Q3 the state reached is stationary.
At Q2 the state reached is oscillatory, with $d$ near $1$.
In all three runs the state reached persists below onset, so each jump shows hysteresis (\autoref{fig:hyst}, \autoref{tab:lw}).
At Q2 it survives twelve linear times at $\lambda/\varepsilon^2=-0.05$.

At A2, where the predicted transition is continuous, a sweep of $\lambda$ up through onset and back follows the traveling wave of~\eqref{eq:nf} (\autoref{fig:hyst}).

\subsection{Long-wave laws}\label{sec:num-lw}

The points Q1--Q3 have $\theta=-0.09$, $-0.20$ and $-0.38$.
As \autoref{thm:longwave} predicts in the limit $\varepsilon\to0$, at $\varepsilon=0.1$ the solution is a traveling wave at Q1 and jumps at Q2 and Q3 (\autoref{tab:lw}).

\begin{table}[ht]
\centering
\small
\begin{tabular}{llllll}
\toprule
point & $\lambda/\varepsilon^2$ & prediction & $\mathcal A$ & $d$ & state\\
\midrule
\multirow{2}{*}{Q1} & $0.5$ & TW, $\mathcal A=0.125$ & $0.124$ & $0.00$ & TW
\\
& $-0.25$ & homogeneous & $0.00$  &        & homogeneous
\\
\cmidrule{1-6}
\multirow{4}{*}{Q2} & $0.5$ & jump & $0.27$  & $0.97$ & oscillatory
\\
& $0.05$ & jump & $0.28$  & $0.99$ & oscillatory
\\
& $-0.05$ & --- & $0.26$  & $0.92$ & oscillatory
\\
& $-0.25$ & --- & $0.00$  &        & homogeneous
\\
\cmidrule{1-6}
\multirow{2}{*}{Q3} & $0.5$ & jump & $0.64$  & $0.00$ & stationary
\\
& $-0.25$ & --- & $0.63$  & $0.00$ & stationary
\\
\bottomrule
\end{tabular}
\caption{Runs at Q1--Q3.
Below onset the runs at Q2 and Q3 start from the large state reached above onset, which lies outside the reduction.}
\label{tab:lw}
\end{table}

\emph{Standing wave window.}
At each $\varepsilon$ we take one point inside the window ($W<W_1$) and two outside, with $W_1$ from the exact coefficients.
Near the window $\Re(\zeta-\xi)=O(\varepsilon\Re\zeta)$ (\autoref{lem:layer}), and the selection is slow.
So these runs last $12/\varepsilon$ linear times.
Each run starts from the mixed state $Aqe^{i\varepsilon x}+B\bar qe^{i\varepsilon x}+\text{c.c.}$ of~\eqref{eq:expansion} with $\abs B/\abs A=0.6$, so that $d$ starts near $0.6$.
Since the convergence to the end state is slow, $d$ of~\eqref{eq:diag} is measured over the last sixteenth of each run.
\autoref{thm:window}(a) predicts a standing wave ($d$ near $1$) for $W<W_1$ and a traveling wave ($d$ near $0$) for $W>W_1$ (\autoref{tab:window}).

\begin{table}[ht]
\centering
\small
\begin{tabular}{llll}
\toprule
$\varepsilon$ & $\bar\varphi_1$ & $W/W_1$ & $d$\\
\midrule
$0.2$  & $0.754$ & $0.85$ & $0.98$\\
$0.2$  & $0.728$ & $1.15$ & $0.09$\\
$0.2$  & $0.708$ & $1.35$ & $0.002$\\
\addlinespace
$0.14$ & $0.760$ & $0.85$ & $0.99$\\
$0.14$ & $0.737$ & $1.15$ & $0.06$\\
$0.14$ & $0.720$ & $1.35$ & $0.001$\\
\addlinespace
$0.1$  & $0.771$ & $0.85$ & $0.99$\\
$0.1$  & $0.753$ & $1.15$ & $0.06$\\
$0.1$  & $0.740$ & $1.35$ & $0.001$\\
\bottomrule
\end{tabular}
\caption{Runs near the window, at $\lambda/\varepsilon^2=0.1$, $\kappa=1$, $\rho=0$, $\alpha=1$, $\sigma_1=\sigma_2$ and $\bar\varphi_2=0$.
}
\label{tab:window}
\end{table}

\subsection{Brauns--Marchetti model}\label{sec:num-bm}

\begin{figure}[t]
\centering
\includegraphics{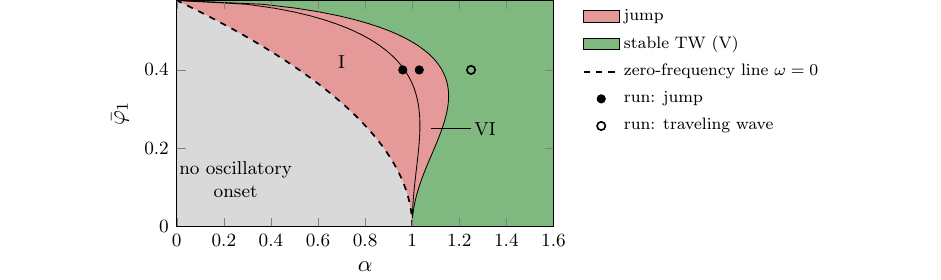}%
\caption{Brauns--Marchetti model.
Signs of the formal long-wave coefficients ($\varepsilon\to0$, \autoref{prop:bm}), not a simulation, over $\alpha$ and $\bar\varphi_1$.
The points are the runs of \autoref{sec:num-bm}.
}
\label{fig:bm}
\end{figure}

At $\lambda=0$, $\eta=-\sigma_2=1-3\bar\varphi_1^2-\varepsilon^2$.
The runs are at $\bar\varphi_1=0.4$ in the parameters of \autoref{prop:bm}, at $(\alpha,\varepsilon)=(1.25,0.2)$, $(0.96,0.2)$ and $(1.03,0.1)$.
Each run has two stages.
The first starts from small noise at $\lambda/\varepsilon^2=0.1$ and the second from its final state at $\lambda/\varepsilon^2=-0.05$.
All three runs show the transition type that the criterion of \autoref{prop:bm}(a) predicts (\autoref{fig:bm}).
At $\alpha=1.25$ the transition is continuous, with observed amplitude $\mathcal A=0.173$ against the predicted $0.181$ for the traveling wave of~\eqref{eq:waves}.
At $\alpha=0.96$ and $\alpha=1.03$ the solution jumps to a traveling wave that persists below onset.

\section{The coefficient of \texorpdfstring{$\tau^2$}{tau squared} in the uniform expansion}\label{app:tau2}

We compute the coefficient of $\tau^2$ in $\Re(\zeta-\xi)$ at $y=0$, which the proof of \autoref{lem:layer} uses.
As there, $\tau=\varepsilon^2/\omega^2$ and $y=\omega^2$, so that $J_2=J-3\tau y\operatorname{diag}(1,\kappa)$ by~\eqref{eq:J2}.
By~\eqref{eq:cubic}, $\Re(\zeta_c-\xi_c)=3\alpha P\,\tau y$, which has no term in $\tau^2$.
By~\eqref{eq:zetaxi},
\[
\Re(\zeta_q-\xi_q)=-2\tau\,(yT_h-yT_g),\qquad
T_h:=\Re\,p\,b(\bar q,h),\qquad T_g:=\Re\,p\,b(q,g).
\]
So the coefficient is $-2$ times the coefficient of $\tau$ in $yT_h-yT_g$ at $y=0$.
We use $q=(P,q_2)$ with $q_2=i\omega-\eta$, for which
\[
p=\frac{(-\bar q_2,\ P)}{2i\omega P},\qquad
\abs{q_2}^2=r^2=\eta^2+y,\qquad
r^2+q_2^2=-2\eta q_2,\qquad
\Im q_2=\Im(-\bar q_2)=\omega .
\]

\emph{The term $T_g$.}
The vector $b(q,\bar q)=(3\bar\varphi_1P^2,\ 3\bar\varphi_2r^2)^T$ is real, so $g$ of~\eqref{eq:hg} is real, and
\[
p\,b(q,g)=\frac{3}{2i\omega}\bigl(-\bar q_2\,\bar\varphi_1g_1+q_2\,\bar\varphi_2g_2\bigr),
\qquad\text{so}\qquad
T_g=\tfrac32\bigl(\bar\varphi_1g_1+\bar\varphi_2g_2\bigr).
\]
We invert $J_2$ explicitly.
The products of $\bar\varphi_1\bar\varphi_2$ cancel, and with $\det J_2=y\,(1+3\eta(1-\kappa)\tau+9\kappa\tau^2y)$ from~\eqref{eq:dets} we get
\[
yT_g=9\,\frac{-\eta\,(P^2\bar\varphi_1^2-r^2\bar\varphi_2^2)-3\tau y\,(\kappa P^2\bar\varphi_1^2+r^2\bar\varphi_2^2)}{1+3\eta(1-\kappa)\tau+9\kappa\tau^2y}.
\]

\emph{The term $T_h$.}
By~\eqref{eq:dets}, $\det(2i\omega I-4J_2)=12y\,(\Delta_1+i\omega\Delta_2)$ with
\[
\Delta_1:=1+4\eta(1-\kappa)\tau+12\kappa\tau^2y,\qquad\Delta_2:=2(1+\kappa)\tau .
\]
We have $b(q,q)=(3\bar\varphi_1P^2,\ 3\bar\varphi_2q_2^2)^T$ and $p\,b(\bar q,h)=\frac{3}{2i\omega}\,\bar q_2\bigl(\bar\varphi_2h_2-\bar\varphi_1h_1\bigr)$.
We invert $2i\omega I-4J_2$ explicitly and use $r^2+q_2^2=-2\eta q_2$ and $q_2\bar q_2=r^2$, which gives
\[
p\,b(\bar q,h)=\frac{3i}{2\omega y}\,\frac{\Gamma_1+i\omega\Gamma_2}{\Delta_1+i\omega\Delta_2},
\]
where $\Gamma_1$ and $\Gamma_2$ are real,
\[
\begin{aligned}
\Gamma_1&:=(4\eta^2-12\eta\tau y-2y)\,r^2\bar\varphi_2^2+(4\eta^2+12\kappa\eta\tau y-2y)\,P^2\bar\varphi_1^2+8\eta Pr^2\bar\varphi_1\bar\varphi_2,\\
\Gamma_2&:=(-6\eta+12\tau y)\,r^2\bar\varphi_2^2+(6\eta+12\kappa\tau y)\,P^2\bar\varphi_1^2 .
\end{aligned}
\]
Taking the real part gives
\[
yT_h=-\frac32\,\frac{\Gamma_2\Delta_1-\Gamma_1\Delta_2}{\Delta_1^2+y\Delta_2^2}.
\]

\emph{The coefficient.}
We set $\Lambda_\pm:=P\bar\varphi_1\pm\eta\bar\varphi_2$.
At $y=0$ we have $r^2=\eta^2$, $\Gamma_1=4\eta^2\Lambda_+^2$ and $\Gamma_2=6\eta\Lambda_+\Lambda_-$, so
\[
yT_g=\frac{-9\eta\Lambda_+\Lambda_-}{1+3\eta(1-\kappa)\tau},\qquad
yT_h=\frac{-9\eta\Lambda_+\Lambda_-}{1+4\eta(1-\kappa)\tau}+\frac{12\eta^2(1+\kappa)\Lambda_+^2\,\tau}{(1+4\eta(1-\kappa)\tau)^2}.
\]
The two are equal at $\tau=0$, in agreement with~\eqref{eq:quadratic}.
The coefficient of $\tau$ in $yT_h-yT_g$ is
\[
36\eta^2(1-\kappa)\Lambda_+\Lambda_-+12\eta^2(1+\kappa)\Lambda_+^2-27\eta^2(1-\kappa)\Lambda_+\Lambda_-
=3\eta^2\Lambda_+\bigl(4(1+\kappa)\Lambda_++3(1-\kappa)\Lambda_-\bigr).
\]
Since $4(1+\kappa)\Lambda_++3(1-\kappa)\Lambda_-=P(\kappa+7)\bar\varphi_1+\eta(7\kappa+1)\bar\varphi_2$, the coefficient of $\tau^2$ in $\Re(\zeta-\xi)$ at $y=0$ is
\[
-6\eta^2\bigl(P\bar\varphi_1+\eta\bar\varphi_2\bigr)\bigl(P(\kappa+7)\bar\varphi_1+\eta(7\kappa+1)\bar\varphi_2\bigr).
\]

\section*{Code and data availability}

The \texttt{o2sym} package~\cite{o2symzenodo} evaluates the coefficients of~\eqref{eq:nf} from the formulas of~\cite{ozersengultiryakioglu2026}.
The supplementary scripts are archived on Zenodo~\cite{nrchscripts}, with a list that maps each script to the statement it checks.
They extract the coefficients independently of \texttt{o2sym}.
The two routes agree to machine precision at $294$ random admissible parameter sets for~\eqref{eq:nrch} and at $40$ for~\eqref{eq:gen}.
At $\varepsilon=0.003$ the criterion of \autoref{thm:general} gives the region found by \texttt{o2sym} at all $353$ random sets away from the boundaries.
The data of the tables and figures are regenerated by these scripts.

\section*{Statements and declarations}

\emph{Competing interests.} The author declares no competing interests.
\emph{Funding.} The author did not receive support from any organization for the submitted work.

\emph{Use of generative AI and AI-assisted technologies.} AI-based tools were used for symbolic and numerical computations and for drafting the text.
The author reviewed all content and takes full responsibility.

\bibliographystyle{abbrv}
\bibliography{nrch}

\end{document}